\documentclass[11pt, letterpaper, reqno]{amsart}

\usepackage{xpatch}
\usepackage{amsfonts}
\usepackage{amsmath}
\usepackage{amsthm}
\usepackage{amssymb}
\usepackage{dsfont}
\usepackage{physics}
\usepackage{bbm}
\usepackage{bm}
\usepackage{url}
\usepackage{mathrsfs} 
\usepackage{setspace,lipsum}
\usepackage[shortlabels]{enumitem}
\usepackage{xcolor}
\usepackage{hyperref}

\usepackage{comment}
\usepackage{graphicx}

\usepackage{accents}
\usepackage{microtype}

\hypersetup{
    colorlinks,
    linkcolor={red!50!black},
    citecolor={red!50!black},
    urlcolor={blue!80!black}
}

\usepackage[nameinlink]{cleveref}

\renewcommand{\S}{\mathbb{S}}

\newcommand{\E}{\mathbb{E}}

\newcommand{\N}{\mathbb{N}}
\newcommand{\cA}{\mathcal{A}}

\newcommand{\cH}{\mathcal{H}}

\newcommand{\cP}{\mathcal{P}}
\newcommand{\A}{\mathbb{A}}

\newcommand{\eps}{\varepsilon}

\newcommand{\bpi}{\bm{\pi}}

\DeclareMathOperator*{\argmax}{arg\,max}
\DeclareMathOperator*{\argmin}{arg\,min}

\newtheorem{theorem}{Theorem}[section]
\newtheorem{assumption}{Assumption}[section]
\newtheorem{corollary}{Corollary}[section]
\newtheorem{lemma}{Lemma}[section]
\newtheorem{proposition}{Proposition}[section]

\newtheorem{definition}{Definition}[section]
\newtheorem{remark}{Remark}[section]
\newtheorem{example}{Example}[section]

\newcommand{\ignore}[1]{}

\numberwithin{equation}{section} 
\allowdisplaybreaks 

\colorlet{yyred}{red!50!black}

\makeatletter
\xpatchcmd\NAT@citex
 {%
  \@citea\NAT@hyper@{%
    \NAT@nmfmt{\NAT@nm}%
    \hyper@natlinkbreak{\NAT@aysep\NAT@spacechar}{\@citeb\@extra@b@citeb}%
    \NAT@date
  }%
 }
 {%
  \@citea
  \NAT@nmfmt{\NAT@nm}%
  \NAT@aysep\NAT@spacechar
  \NAT@hyper@{\NAT@date}%
 }
 {}{}
\xpatchcmd\NAT@citex
 {%
  \@citea\NAT@hyper@{%
    \NAT@nmfmt{\NAT@nm}%
    \hyper@natlinkbreak{\NAT@spacechar\NAT@@open\if*#1*\else#1\NAT@spacechar\fi}%
    {\@citeb\@extra@b@citeb}%
    \NAT@date
  }%
 }
 {
  \@citea
    \NAT@nmfmt{\NAT@nm}%
    \NAT@spacechar\NAT@@open\if*#1*\else#1\NAT@spacechar\fi
    \NAT@hyper@{\NAT@date}%
 }
 {}{}
\makeatother

\title{Robust Markov Decision Processes under Static Model Uncertainty}

\author[]{Peinan Li}
\address{School of Mathematics and Statistics, University of Sydney}
\email{peli0098@uni.sydney.edu.au}
\author[]{Zhou Zhou}
\address{School of Mathematics and Statistics, University of Sydney}
\email{zhou.zhou@sydney.edu.au}
\date{\today}

\date{\today}

\begin{document}
\begin{sloppypar}
\maketitle
\setlength{\parindent}{2em}
\pagenumbering{arabic}

\begin{abstract}
We consider a robust Markov decision process (MDP) with relaxed control strategies under static model uncertainty, where the transition law depends on an unknown parameter that remains fixed throughout the entire time horizon. We establish strong duality when both the state and action spaces are uncountable, showing that the value of the robust MDP coincides with that of a Bayes-adaptive MDP under the worst-case prior. This result enables us to characterize the value function via a dynamic programming equation on the space of probability distributions over the model parameters, but does not necessarily yield an optimal strategy for the original problem. To address this issue, we modify the problem by discretising the action space and introducing entropy regularization. We show that the modified problem admits a unique saddle point, which, together with the associated value function, can be characterized via a dynamic programming equation. Moreover, this saddle point constitutes an approximate saddle point for the original problem, with an approximation error controlled by the action space discretisation and entropy regularization.
\end{abstract}

\section{Introduction}

Markov decision processes (MDPs) \cite{puterman2014markov} provide a fundamental framework for sequential decision-making in stochastic environments. In an MDP, a policy is evaluated under a transition law that specifies how the state evolves in response to each action. When the transition law is estimated from limited data, a policy that performs well under the estimated model may perform poorly under the true model. Robust MDPs address this issue by seeking a policy that maximises the worst-case expected return over a set of plausible transition kernels, referred to as the uncertainty set. Most of the literature on robust MDPs assumes that the uncertainty set is rectangular, meaning that admissible transition laws can be chosen independently across states or state–action pairs. This rectangular structure enables the treatment of model uncertainty within the framework of the dynamic programming principle \cite{iyengar2005robust, nilim2005robust, wiesemann2013robust}.

The situation is fundamentally different when the true but unknown model does not evolve over time, for instance, when a fixed model parameter governs transitions throughout the entire time horizon. In this case, the parameter may couple transition probabilities across states and actions, so the resulting uncertainty set need not be rectangular. Minimizing over the model uncertainty set separately at each stage becomes problematic, as the decision-maker may learn about the underlying model from successive observations. Consequently, the standard dynamic programming principle may no longer be directly applicable. The literature on robust MDPs under non-rectangular transition uncertainty remains relatively limited \cite{gadot2024solving, li2026policy,wang2026non}. 

In this paper, we investigate robust MDPs under static model uncertainty, where the transition law depends on an unknown parameter that remains fixed throughout the entire time horizon. Specifically, we study the following robust MDP
\begin{align}
\label{eq030}	R(s):=\sup_{\bm{\pi}}\inf_{\theta\in\Theta}V(s,\bm{\pi},\theta)\quad \text{where}\quad V(s,\bm{\pi},\theta) = \displaystyle \mathbb{E}^{\theta,\pi}_s\left[\sum_{t=0}^T\gamma^tr(S_t,A_t)\right],
\end{align}
where $\Theta$ denotes the model uncertainty set, $\bpi$ is a relaxed strategy that depends on the history of states and actions, $S$ is the underlying controlled Markov process with $S_0=s$, and $A$ is the realized action process. Here, the true but unknown model parameter remains fixed over time, and the underlying family of transition kernels need not be rectangular. Our goal is to characterize the robust value and construct an (approximately) optimal control strategy.

In our first main result (Theorem \ref{theorem 2.1}), we establish strong duality, allowing both the state and action spaces to be uncountable:
\begin{align}
\label{eq031}	\resizebox{0.93\textwidth}{!}{$\displaystyle \sup_{\bm{\pi}\in\mathcal{A}^r}\inf_{\theta\in\Theta}V(s,\bm{\pi},\theta) = \sup_{\bm{\pi}\in\mathcal{A}^r}\inf_{q\in\mathcal{P}(\Theta)}V(s,\bm{\pi},q) = \inf_{q\in\mathcal{P}(\Theta)}\sup_{\bm{\pi}\in\mathcal{A}^r}V(s,\bm{\pi},q) = \inf_{q\in\mathcal{P}(\Theta)}\sup_{\bm{\alpha}\in\mathcal{A}}V(s,\bm{\alpha},q)$}.
\end{align}
Here, $\mathcal{P}(\Theta)$ denotes the set of probability measures on $\Theta$, $\bm{\alpha}$ represents a pure strategy, and with a slight abuse of notation $V(s,\bm{\pi},q):=\int_{\Theta}V(s,\bm{\pi},\theta)q(d\theta)$. Moreover, we establish the existence of a saddle point $(\bm{\pi}^*,q^*)$ when both the state and action spaces are finite. In \eqref{eq031} each $q\in\mathcal{P}(\Theta)$ can be interpreted as a prior distribution over the models. For a fixed $q\in\mathcal{P}(\Theta)$, the problem
$$\widetilde V(s,q):=\displaystyle \sup_{\bm{\alpha}}V(\bm{\alpha},q) = \sup_{\bm{\pi}}V(\bm{\pi},q)$$
is a Bayes-adaptive MDP, and \eqref{eq031} shows that the robust value coincides with the value of the Bayes-adaptive MDP under the worst-case prior. Importantly, the value function $\widetilde V(s,q)$ can be characterized simultaneously for all \((s,q)\) by a single dynamic programming equation, from which the robust value \(R(s)=\inf_{q\in\mathcal P(\Theta)}\widetilde V(s,q)\) can be obtained.

On the other hand, although the strategy component $\bm{\pi}^*$ of a saddle point for \eqref{eq031} is robustly optimal for \eqref{eq030}, an arbitrary Bayesian optimal strategy under the worst-case prior \(q^*\) need not be robustly optimal (Remark \ref{remark 2.7}). That is, a strategy $\hat{\bm{\pi}}\in\argmax_\pi V(s,\bm{\pi},q^*)$ (or $ \hat{\bm{\alpha}}\in\argmax_\alpha V(s,\bm{\alpha},q^*)$) may fail to be even approximately optimal for \eqref{eq030}. Consequently, a robustly optimal strategy cannot, in general, be directly recovered from \eqref{eq031} and the associated dynamic programming equation for \(\widetilde V\).

To overcome this difficulty, we draw on the idea in \cite{zhou2025regret} and modify the objective function \(V(s,\pi,q)\) by introducing entropy regularization on the controller’s randomized actions and a strictly convex penalty on the prior distribution. In addition, we truncate the state space to a compact set and discretise the action space to a finite set. We thus consider a modified robust MDP with the following expected payoff:
\begin{align*}
	V_F^{\lambda,\eta}(s,\bm{\pi}^F,q) &:= V_F(s,\bm{\pi}^F,q)+\lambda\int_{\Theta}\mathbb{E}_s^{\theta,\bm{\pi}^F}\left[\sum_{t=0}^T\gamma^t\mathcal{H}(\pi^F_t)\right]q(d\theta)+\eta\psi(q).
\end{align*}
Here, \(V_F\) is a modification of \(V\) in which the transition kernels are modified to be supported on the compact state space, \(\pi_F\) denotes a relaxed strategy on the discretised finite action space, \(\cH\) is Shannon entropy, \(\psi\) is a bounded and strictly convex function on \(\mathcal P(\Theta)\), and \(\lambda,\eta>0\) are the corresponding regularization and penalty parameters, respectively.

For the modified problem, we establish in Proposition \ref{proposition 2.1} the existence of a unique saddle point \((\pi',q')\) for \(V_F^{\lambda,\eta}\). Moreover, in our second main result (Theorem \ref{theorem 2.2}) we show that \((\pi',q')\) is an \(\tilde{\varepsilon}\)-saddle point for the original problem \eqref{eq031} and, in particular, that \(\pi'\) is a \(2\tilde{\varepsilon}\)-optimal control for the original robust MDP \eqref{eq030}. Here, \(\tilde{\varepsilon}\) accounts for the errors arising from regularization and the approximation of the state and action spaces. We emphasise that the value function
\[
\widetilde V_F^{\lambda,\eta}(s,q)
:=\sup_{\pi_F}V_F^{\lambda,\eta}(s,\pi_F,q)
\]
can be obtained simultaneously for all \((s,q)\) by solving a single dynamic programming equation. This enables us to identify the unique minimiser \(q'\) of \(q\mapsto\widetilde V_F^{\lambda,\eta}(s,q)\). The strategy \(\pi'\) is the unique optimiser of the corresponding regularized Bayes-adaptive MDP under \(q'\), which can be recovered alongside the solution of the dynamic programming equation. Thus, both the approximate robust value and the approximately optimal control strategy can be obtained through this approach.

Taken together, our results make a substantial contribution to the literature on robust MDPs with nonrectangular model uncertainty sets. Our central innovation is a reformulation of the robust MDP as a Bayes-adaptive MDP that enables the application of the dynamic programming principle. This approach provides a unified framework for characterizing the value and constructing an optimal or approximately optimal control strategy.


When the model uncertainty set \(\Theta\) is uncountable, numerical implementation requires an additional approximation step through discretization of \(\Theta\), since the associated dynamic programming equation is defined on the infinite-dimensional space of probability distributions over \(\Theta\). Our approach establishes a theoretical foundation for solving nonrectangular robust MDPs and lays the groundwork for developing computational methods. The development and analysis of these methods, including rigorous error bounds for the discretization of \(\Theta\), constitute a central direction for our future research.

\subsection{Related literature}

Much of the literature on robust MDPs exploits rectangularity to obtain dynamic programming formulations; broader overviews appear in \cite{grand2026robust,ou2025sequential,suilen2024robust}. Under \((s,a)\)-rectangularity, admissible transition distributions can be selected independently across state-action pairs. This structure underlies the robust dynamic programming results of Iyengar \cite{iyengar2005robust} and Nilim and El Ghaoui \cite{nilim2005robust,nilim2003robustness}. In a general-state setting, Neufeld, Sester, and Šikić \cite{neufeld2023markov} establish a local-to-global dynamic programming principle with state–action-wise transition uncertainty, without requiring a common dominating measure. The more general \(s\)-rectangular structure permits coupling across actions within each state while retaining a product structure across states. Wiesemann, Kuhn, and Rustem \cite{wiesemann2013robust} study this broader structure, while Xu and Mannor \cite{xu2010distributionally} consider a related distributionally robust framework involving ambiguity about the distribution of model parameters. Chen and Huang \cite{chen2024accelerated} develop accelerated policy-gradient methods for \(s\)-rectangular robust MDPs using entropy regularization, with extensions to large state spaces.

Structured extensions accommodate dependence across states while preserving tractability under additional assumptions. Goyal and Grand-Clément \cite{goyal2023robust} study \(r\)-rectangularity, imposing a product structure on shared uncertain factors to obtain dynamic programming formulations. Mannor, Mebel, and Xu \cite{mannor2016robust} introduce \(k\)-rectangularity, which bounds the number of possible conditional projections and permits finite-horizon solution methods through state augmentation under their transition-observation assumptions. Grand-Clément, Si, and Wang \cite{grand2026dynamic} characterize compatibility with state-wise and state–action-wise Bellman recursions. For compact convex uncertainty sets and general next-state-dependent rewards, these properties correspond to \(s\)- and \((s,a)\)-rectangularity, respectively; restricting rewards to the current state and action permits weaker conditions, including \(r\)-rectangularity.

Li and Shapiro \cite{li2025rectangularity} provide a unified treatment of static and dynamic-game formulations of finite-horizon robust MDPs under several rectangularity structures. They distinguish formulation equivalence from strong duality, with the latter additionally requiring convex state-wise uncertainty sets in their \(s\)-rectangular result. For average-reward problems, Grand-Clément, Petrik, and Vieille \cite{grand2026beyond} establish strong duality and stationary deterministic optimal policies under compact \((s,a)\)-rectangular uncertainty. Under \(s\)-rectangularity, optimal policies may fail to exist, and restricting the controller to stationary policies can create a duality gap. In partially observable models, Bovy et al. \cite{bovy2024imprecise} develop a robust MDP framework encompassing rectangular and nonrectangular uncertainty, showing that temporal commitment and the order of play can affect values and policies. In particular, static and dynamic uncertainty can yield different values even under \((s,a)\)-rectangularity.

For general nonrectangular transition uncertainty, Li, Kuhn, and Sutter \cite{li2026policy} develop policy-gradient algorithms for discounted robust MDPs within the class of stationary policies. Satheesh et al. \cite{satheesh2026provably} study parameterized policies under \(s\)-rectangular and nonrectangular uncertainty, obtaining error bounds that include a residual approximation term in the nonrectangular case. Wang and Si \cite{wang2026non} consider nonrectangular average-reward problems with a fixed unknown transition kernel. They show that policies achieving uniformly sublinear expected regret are robustly optimal and characterize the robust value through model-specific optimal gains. In the distinct setting of reward uncertainty with known transitions, Gadot et al. \cite{gadot2024solving} establish strong duality and the sufficiency of stationary policies for compact convex reward uncertainty sets.

A closely related work is Zhou \cite{zhou2025regret}, which uses a Bayesian minimax representation and entropy regularization to characterize the exact regret bound for discounted multi-armed bandits and construct approximately optimal strategies. The present work extends this approach to robust MDPs with general state and action spaces under static model uncertainty, where actions affect both state evolution and learning about the unknown model. This extension requires additional minimax arguments for controlled Markov dynamics. It also introduces action-space discretisation and state-space truncation, together with estimates controlling their effects on the robust value and policy optimality. These state and action approximation steps are not involved in the analysis of \cite{zhou2025regret}.

The rest of the paper is organized as follows. Section 2 formulates the robust MDP and establishes our first and second main results in Sections 2.1 and 2.2, respectively. Section 3 provides the proofs of the results in Section 2.

\subsection{Notation}
\noindent Denote $\mathbb{N}:=\{0,1,...\}$ and $\mathbb{N}^+:=\{1,2,...\}$. For Polish space $\mathbb{X}$, we denote by $\mathcal{B}(\mathbb{X})$ the collection of Borel subsets of $\mathbb{X}$, and $\mathcal{P}(\mathbb{X})$(resp. $\mathcal{D}(\mathbb{X})$) the set of probability measure (resp. density) on $(\mathbb{X},\mathcal{B}(\mathbb{X}))$. Unless otherwise specified, probability measure in the underlying spaces are equipped with the weak topology. Let $\mathbb{X}^{\mathbb{N}}:=\mathbb{X}\times\mathbb{X}\times\cdots$ be the Cartesian product of countably many $\mathbb{X}$. For $x,y$ in the same metric space, we write $|x-y|$ for the distance between $x$ and $y$. Moreover, for $N\in\mathbb{N}^+$ and vectors $\bm{x},\bm{y}\in\mathbb{X}^N$, we denote $\displaystyle |\bm{x}-\bm{y}|_{\infty} = \max_i\{|x_i-y_i|\}$. Unless specified, measurability throughout this paper refers to Borel measurability. For a random variable $Y$, we denote by $P$ the induced probability measure and we write $Y\sim P$. For a process $X=(X_t)_{t\in\mathbb{N}}$, let $X_{s:t} := (X_{s},X_{s+1},...,X_t)$ for $s,t\in\mathbb{N}$ with $s\leq t$.

\section{Setup and main result}
\noindent In this section, we present the setup and main results (Theorems \ref{theorem 2.1} and \ref{theorem 2.2}) of this paper. Their proofs are relegated to the next section.

Let $\mathbb{S}$ and $\mathbb{A}$ be (uncountable) Polish spaces, which will represent the state and action space respectively. For $\bm{s}=(s_0,s_1,...)$ and $\bm{s}'=(s'_0,s'_1,...)\in\mathbb{S}^{\mathbb{N}}$, define the distance
\begin{align}
    d_{S}(\bm{s}, \bm{s}')=\sum_{t=0}^{\infty}\frac{1}{2^t}\frac{|\bm{s}_t-\bm{s}'_t|}{1+|\bm{s}_t-\bm{s}'_t|} \label{metric for S, A}
\end{align}
under which $\mathbb{S}^{\mathbb{N}}$ is a complete separable metric space. The metric $d_{A}(\cdot,\cdot)$ is defined on $\mathbb{A}^{\mathbb{N}}$ analogously. Let $\Theta$ be a compact Polish space, representing the set of admissible models. Let $\Omega:=\mathbb{S}^{\mathbb{N}}\times\mathbb{A}^{\mathbb{N}}$. Let $S = (S_t)_{t\in\mathbb{N}}$ and $A=(A_t)_{t\in\mathbb{N}}$ be processes on $(\Omega,\mathcal{B}(\Omega))$ such that for $\omega = ((s_0,s_1,...),(a_0,a_1,...))\in\Omega$,
\begin{align*}
    S_t(\omega_t) = s_t\quad \text{and}\quad A_t(\omega_t) = a_t.
\end{align*}
$S$ will be regarded as the controlled Markov process taking value in $\mathbb{S}$ and $A$ as the action process. Specifically, let  
\begin{align}\label{transition kernel} 
    (s,a,\theta) \mapsto P(\cdot|s,a,\theta)\in\mathcal{P}(\mathbb{S}),\ (s,a,\theta)\in\mathbb{S}\times\mathbb{A}\times\Theta. 
\end{align}
be a measurable transition kernel. Given state $S_t=s\in\mathbb{S}$, action $A_t=a\in\mathbb{A}$ and model $\theta\in\Theta$, $S_{t+1}$ is distributed according to $P(\cdot|s,a,\theta)$. For time $t\in\mathbb{N}$, we define $\mathbb{H}_t := \mathbb{S}^{t+1}\times \mathbb{A}^{t}$ the space for history up to $t$ (before choosing an action at $t$). For $t\in\mathbb{N}$, denote $H_t=(S_{0:t},A_{0:t-1})$. Let us define pure and relax strategies in the following.

\begin{definition}\label{def: pure strategy}
    We say $\bm{\alpha} = (\alpha_t)_{t\in\mathbb{N}}$ is a pure strategy, if for each $t\in\mathbb{N}$, $\alpha_t:\mathbb{H}_t\to\mathbb{A}$ is measurable. Denote $\mathcal{A}$ the set of pure strategies.
\end{definition}

\begin{definition}\label{def: relaxed strategy}
    We say $\bm{\pi}=(\pi_t)_{t\in\mathbb{N}}$ is a relaxed strategy, if for each $t\in\mathbb{N}$, $\pi_t:\mathbb{H}_t\to\mathcal{P}(\mathbb{A})$ is measurable. Denote $\mathcal{A}^r$ the set of relaxed strategies.
\end{definition}

\begin{remark} \label{remark 2.1}
    A pure strategy $\bm{\alpha}=(\alpha_t)_{t\in\mathbb{N}}\in\mathcal{A}$ can be regarded as a relaxed strategy in sense that, through the Dirac measure, $\bm{\pi}=(\pi_t)_{t\in\mathbb{N}}\in\mathcal{A}^r$ defined by
    \begin{align*}
        \pi_t(h_t) = \delta_{\alpha_t(h_t)}
    \end{align*}
    is relaxed strategy.
\end{remark}

For $\theta\in\Theta$ and $\bm{\pi}\in\mathcal{A}^r$, we denote $P^{\theta,\bm{\pi}}$ the probability measure on $(\Omega,\mathcal{B}(\Omega))$ such that for each $t\in\mathbb{N}^+$,
\begin{flalign}
\label{eq06}&\text{$\bullet$ given $H_t=h_t=(s_{0:t},a_{0:t-1})\in\mathbb{H}_{t}$, $A_t\sim\pi_t(\cdot|h_t)$;}&&\\
\notag& \text{$\bullet$ conditioned on $(H_t,A_t)=(h_t,a_t)\in\mathbb{H}_t\times\mathbb{A}$, $S_{t+1}\sim P(\cdot|s_t,a_t,\theta)$.}&&
\end{flalign}
Note that once initial state $S_0$ is specified such a probability measure is uniquely determined.

\ignore{
Then, for $\theta\in\Theta$ and $\bm{\alpha}\in\mathcal{A}$, we denote $P^{\theta,\bm{\alpha}}$ on $(\Omega,\mathcal{B}(\Omega))$ such that for every $t\in\mathbb{N}^+$,
\begin{itemize}
    \item given $H_t=h_t=(s_{0:t},a_{0:t-1})\in\mathbb{H}_{t}$, $A_t=\alpha_t(h_t)$;
    \item conditioned on $(H_t,A_t)=(h_t,a_t)\in\mathbb{H}_t\times\mathbb{A}$, $S_{t+1}\sim P(\cdot|s_t,a_t,\theta)$.
\end{itemize}
}

Let $T\in\mathbb{N}\cup\{\infty\}$ be the time horizon and $\gamma\in(0,1]$ be the discount factor. Assume $\gamma<1$ if $T=\infty$. Let $r:\mathbb{S}\times\mathbb{A}\to\mathbb{R}$ be a measurable reward function. Now, we consider the following robust Markov Decision Process (MDP):
            \begin{align}
                R(s):= \sup_{\bm{\pi}\in\mathcal{A}^r}\inf_{\theta\in\Theta}\mathbb{E}^{\theta,\pi}_s\left[\sum^T_{t=0}\gamma^tr(S_t,A_t)\right]
                \label{rewards function 1}
            \end{align}
where $\mathbb{E}^{\theta, \bm{\pi}}_s$ denotes the expectation under the probability measure $P^{\theta,\bm{\pi}}$ given $S_0=s$. The objective is to seek a policy that maximizes the worst-case expected discounted reward over all admissible models $\theta\in\Theta$. Here $\theta$ is static over entire time horizon but unknown to the agent.

\begin{remark}\label{remark 2.2 with example}
    The robust control MDP over pure strategies,
    \begin{align*}
        \hat{R}(s):= \displaystyle \sup_{\bm{\alpha}\in\mathcal{A}} \inf_{\theta\in\Theta}\mathbb{E}^{\theta,\bm{\alpha}}_s\left[\sum_{t=0}^T\gamma^t r(S_t,A_t)\right],
    \end{align*}
    can be strictly smaller than the value of (\ref{rewards function 1}). To illustrate this, consider a one period case $T=1$ with $\Theta = \{\theta_1,\theta_2\}$, $\mathbb{A}=\{a,b\}$ and $\mathbb{S}=\{s, s', s''\}$. Suppose that $S_0=s$, $P(s'|s, a, \theta_1)=1$, $P(s''|s,b,\theta_1)=1$, $P(s'|s, b, \theta_2)=1$ and $P(s''|s, a,\theta_2)=1$. Let payoff be  $10$ at $s'$ and $-10$ at $s''$. We can easily find $\hat{R}(s_0)=-10$ and $R(s_0)=0$.
\end{remark}

\begin{remark}
We emphasize that the model uncertainty considered here is static: in (\ref{rewards function 1}), a single unknown model $\theta$ governs the transition kernel over the entire time horizon. This differs fundamentally from the rectangular model uncertainty commonly considered in the literature, where nature selects a model from $\Theta$ anew at each stage. The static (non-rectangular) model uncertainty setting precludes a direct application of the standard dynamic programming principle (DPP). In particular, the following dynamic programming equation may fail in our setting:
	\begin{align}\label{fail DPP}
		R_t(s)=\sup_{\bm{\pi}\in\cP(\A)}\inf_{\theta\in\Theta}\mathbb{E}^{\theta,\bm{\pi}}\left[r(S_t,A_t)+\gamma R_{t+1}(S_{t+1})\Big|\,S_t=s\right],\quad t=0,1,\dotso,T-1.
	\end{align}
	where
	\begin{align}\label{fail DPP}
		R_t(s) := \sup_{\bm{\pi}\in\mathcal{A}^r}\inf_{\theta\in\Theta}\mathbb{E}_s^{\theta,\bm{\pi}}\left[\sum_{k=0}^{T-t}\gamma^{k}r(S_{k},A_{k})\right],\quad t=0,1,\dotso,T.
	\end{align}
(In particular, $R_0(s)=R(s)$ in (\ref{rewards function 1}).)
    
    To illustrate this, let $T=2$, $\gamma=1$, $\Theta=\{\theta_1,\theta_2\}$, $\mathbb{A} = \{a,b\}$ and $\mathbb{S} = \{x,y\}$,
    \begin{align*}
    	r(x,a) = r(x,b)=10\quad\text{and}\quad r(y,a)=r(y,b)=0.
    \end{align*}
    The transitions are deterministic and given by
    \begin{align*}
    	&P(y|x,a,\theta_1)=P(x|x,b,\theta_1)=1,\quad P(x|y,b,\theta_1)=P(y|y,a,\theta_1)=1,\\
    	&P(x|x,a,\theta_2)=P(y|x,b,\theta_2)=1,\quad P(y|y,b,\theta_2)=P(x|y,a,\theta_2)=1.
    \end{align*}
    Suppose $S_0=x$ and let $p\in[0,1]$ be the probability of choosing $a$ initially. Under static model uncertainty, the controller identifies the model exactly from the observed path $(x, A_0,S_1)$. Thus, at $t=1$, choosing $b$ under $\theta_1$ or $a$ under $\theta_2$ ensures $S_2=x$ and a terminal reward of $10$. Therefore,
    \begin{align*}
    	R_0(x) = \max_{p}\min\{10+10(1-p)+10,\ 10+10p+10\}=25.
    \end{align*}
    
On the other hand, denoting by $p\in[0,1]$ the probability of choosing $a$ at $t=1$, we obtain
    \begin{align*}
    	R_1(x) = 10+\max_{p}\min\{10(1-p),\ 10p\}=15\quad\text{and}\quad R_1(y) = 0+\max_{p}\min\{10(1-p),\ 10p\}=5.
    \end{align*}
As a result,
    \begin{align*}
    	&\sup_{\bm{\pi}\in\mathcal{A}^r}\inf_{q\in\mathcal{P}(\Theta)} \mathbb{E}^{\theta,\bm{\pi}}_s[r(S_0,A_0)+R_1(S_1)] \\
    	& = 10+\max_{p}\min\{pR_1(y)+(1-p)R_1(x), pR_1(x)+(1-p)R_1(y)\} = 20\neq R_0(x).
    \end{align*}
    Therefore, \eqref{fail DPP} fails.
\end{remark}

\subsection{First main result}
\noindent Assume there exists $P^*\in \mathcal{P}(\mathbb{S})$ such that for any $(s,a,\theta)\in\mathbb{S}\times\mathbb{A}\times\Theta$, $P(\cdot|s,a,\theta)\ll P^*(\cdot)$. Denote the Radon-Nikodym derivative as
$$f(s'|s,a,\theta):=\frac{P(ds'|s,a,\theta)}{P^*(ds')}.$$
We make the following assumptions.
\begin{assumption}\label{assumption 2.1}
\leavevmode
\begin{itemize}
    \item[i)] There exists a constant $M\in[1,+\infty)$ such that 
    \begin{gather}
        \displaystyle |r(s,a)| \leq M \quad and \quad |f(s'|s,a,\theta)|\leq M,\quad \forall(s,s',a,\theta)\in\mathbb{S}^2\times\mathbb{A}\times\Theta.
        \label{equ assumption 2.1}
    \end{gather}
    \item[ii)] For each fixed $(s',s,a)\in\mathbb{S}^2\times\mathbb{A}$, the map
    \begin{align} \label{rho theta a}
    	\theta\mapsto f(s'|s,a,\theta)
    \end{align}
    is continuous on $\Theta$.
\end{itemize}
\end{assumption}
%
%

For $q\in\mathcal{P}(\Theta)$, $\bm{\pi}\in\mathcal{A}^r$ and $s\in\mathbb{S}$, define
            \begin{align}\label{orignal V}
                V(s,\bm{\pi},q) = \displaystyle \int_\Theta\mathbb{E}^{\theta,\pi}_s\left[\sum_{t=0}^T\gamma^tr(S_t,A_t)\right]q(d\theta).
            \end{align}
For $\theta\in\Theta$, with a slight abuse of notation, we write $V(s,\bm{\pi}, \theta)=V(s,\bm{\pi},\delta_{\theta})$. For $\bm{\alpha}\in\mathcal{A}$, we define $V(s,\bm{\alpha},q)$ and $V(s,\bm{\alpha},\theta)$ analogously. We now state our first main result.

\begin{theorem}\label{theorem 2.1}
    Fix $s\in\mathbb{S}$ and suppose Assumption \ref{assumption 2.1} holds. If either $\Theta$ is compact or both $\mathbb{S}$ and $\mathbb{A}$ are finite, then
    \begin{align}
        \resizebox{0.93\textwidth}{!}{$\displaystyle \sup_{\bm{\pi}\in\mathcal{A}^r}\inf_{\theta\in\Theta}V(s,\bm{\pi},\theta) = \sup_{\bm{\pi}\in\mathcal{A}^r}\inf_{q\in\mathcal{P}(\Theta)}V(s,\bm{\pi},q) = \inf_{q\in\mathcal{P}(\Theta)}\sup_{\bm{\pi}\in\mathcal{A}^r}V(s,\bm{\pi},q) = \inf_{q\in\mathcal{P}(\Theta)}\sup_{\bm{\alpha}\in\mathcal{A}}V(s,\bm{\alpha},q)$}
        \label{theorem 2.1 equ}
    \end{align}
    Moreover, if $\Theta$ is compact and both $\mathbb{S}$ and $\mathbb{A}$ are finite, then there exists a saddle point $( \bm{\pi}^*,q^*)\in\mathcal{A}^r\times\mathcal{P}(\Theta)$ for (\ref{orignal V}), i.e.,
    \begin{align}\label{saddle point in Theorem 2.1}
    	V(s,\bm{\pi},q^*)\leq V(s,\bm{\pi}^*,q^*)\leq V(s,\bm{\pi}^*,q),\quad \forall(\bm{\pi},q)\in\mathcal{A}^r\times\mathcal{P}(\Theta).
    \end{align}
\end{theorem}
%

\begin{remark}
    For a fixed prior $q\in\mathcal{P}(\Theta)$, define 
    \begin{align}
        \displaystyle \widetilde V(s,q):=\sup_{\bm{\alpha}\in\mathcal{A}}V(s,\bm{\alpha},q)
        \label{pure strategy V}
    \end{align}
    the optimal value of the Bayes-Adaptive MDP (BAMDP) with initial state $s$ and prior $q$. Consequently, Theorem \ref{theorem 2.1} implies that the robust reward $R=\displaystyle \sup_{\bm{\pi}\in\mathcal{A}^r}\inf_{\theta\in\Theta}V(s,\bm{\pi},\theta)$ is equal to the infimum of the BAMDP optimal value over all priors. 
\end{remark}

\begin{remark}\label{remark 2.5}
The significance of Theorem \ref{theorem 2.1} lies in that, the family of values $\left\{\widetilde V(s,q):\ s\in\S,\ q\in\cP(\Theta)\right\}$ and thus  $\left\{R(s)=\inf_{q\in\cP(\Theta)}\widetilde V(s,q):\ q\in\cP(\Theta)\right\}$ can be simultaneously obtained by solving the same dynamic programming equation on $\mathbb{S}\times\mathcal{P}(\Theta)$. For $T=\infty$, the dynamic programming equation is 
            \begin{align}\label{Bellman optimal equ}
                \widetilde V(s,q) = \sup_{a\in\mathbb{A}} \left\{r(s,a)+\gamma\int_{\Theta}\int_{ \mathbb{S}}\widetilde V(s',q_{s,s',a})P(ds'|s,a,\theta)q(d\theta) \right\},
            \end{align}
    where $q_{s,s',a}\in\mathcal{P}(\Theta)$ denotes the posterior distribution obtained from $q\in\mathcal{P}(\Theta)$ after observing $s'\in\mathbb{S}$. Whenever the denominator is positive, it is given by
            \begin{align*}
                q_{s,s',a}(d\theta)=\frac{f(s'|s,a,\theta)q(d\theta)}{\int_\Theta f(s'|s,a,\tilde{\theta})q(d\tilde{\theta})},\quad(s',s,a)\in\mathbb{S}^2\times\mathbb{A}.
            \end{align*}
Since $0<\gamma<1$, by contraction mapping theorem, \eqref{Bellman optimal equ} has a unique bounded solution. For finite time horizon, the corresponding time-dependent value functions are obtained through an analogous backward recursion.
\end{remark}

\begin{remark}
As indicated by the example from Remark \ref{remark 2.2 with example}, it is possible that
    \begin{align*}
        \sup_{\bm{\alpha}\in\mathcal{A}}\inf_{q\in\mathcal{P}(\Theta)} V(s,\bm{\alpha},q)<\inf_{q\in\mathcal{P}(\Theta)}\sup_{\bm{\alpha}\in\mathcal{A}} V(s,\bm{\alpha},q).
    \end{align*}
Similarly, it could also be the case that
    \begin{align*}
    \sup_{\bm{\pi}\in\mathcal{A}^r}\inf_{\theta\in\Theta} V(s,\bm{\pi},\theta)<\inf_{\theta\in\Theta}\sup_{\bm{\pi}\in\mathcal{A}^r} V(s,\bm{\pi},\theta).
    \end{align*}
  For instance, in the example from Remark \ref{remark 2.2 with example} we have that
  $$    \sup_{\bm{\pi}\in\mathcal{A}^r}\inf_{\theta\in\Theta} V(s,\bm{\pi},\theta)=0<10=\inf_{\theta\in\Theta}\sup_{\bm{\pi}\in\mathcal{A}^r} V(s,\bm{\pi},\theta).$$.
\end{remark}

\begin{remark}\label{remark 2.7}
    Suppose $q^*$ is the prior component of the saddle point in Theorem \ref{theorem 2.1} and thus the optimizer of $\inf_{q\in\cP(\Theta)}\widetilde V(s, q)$, and suppose $\hat{\bm{\pi}}$ is a maximizer of $\sup_{\pi\in\mathcal{A}^r}V(s,\bm{\pi},q^*)$. In general, $(\hat{\bm{\pi}},q^*)$ need not be a saddle point, nor $\hat{\bm{\pi}}$ be optimal for original problem (\ref{rewards function 1}). In the one period example of Remark \ref{remark 2.2 with example}, $q^*\sim(\frac{1}{2},\frac{1}{2})$\footnote{The notation $q^*\sim(1/2,1/2)$ indicate that $q^*$ assigns $q^*(\theta_1)=q^*(\theta_2)=\frac{1}{2}$ on $\Theta=\{\theta_1,\theta_2\}$.} is the unique optimizer for $\inf_{q}\widetilde V(s_0,q)$; $\hat{\bm{\pi}}=(1,0)$ is a maximizer of $\sup_{\bm{\pi}}V(s_0,\bm{\pi},q^*)$ but not optimal for \eqref{rewards function 1}. 
    
    To address this dilemma, following \cite{zhou2025regret} we introduce a regularized objective function in the next subsection. Let $\widetilde V^{\eta,\lambda}$ and $V^{\eta,\lambda}$ denote the regularized versions of $\widetilde V$ and $V$ respectively. The regularization yields a unique optimizer $q^*$ for $\inf_{q}\widetilde V^{\eta,\lambda}(s,q)$ and a unique optimizer $\bm{\pi}^*$ for $\sup_{\bm{\pi}}V^{\eta,\lambda}(s,\bm{\pi},q^*)$ and $\displaystyle \sup_{\bm{\pi}}\inf_{\theta}V^{\eta,\lambda}(s,\bm{\pi},\theta)$. We will further show that the $\bm{\pi}^*$ is approximately optimal strategy for original problem (\ref{rewards function 1}).
\end{remark}

\subsection{Second main result}
In this subsection we assume the action space $\mathbb{A}$ is bounded and may be uncountable. To simplify the analysis, we first restrict admissible actions to a finite subset of $\mathbb{A}$ and impose relatively strong conditions in Assumption \ref{assumption 2.2}; we establish Proposition \ref{proposition 2.1} accordingly. Next, we relax some of these conditions and build the second main result Theorem \ref{theorem 2.2}. 

To start with, fix $\ell\in\N^+$ and let
$$\mathbb{A}^F=\{a^1,a^2,...,a^{\ell}\}\subset\mathbb{A}$$
be a finite admissible action set. By Definition \ref{def: relaxed strategy}, for $t\in\mathbb{N}$ and $h_t\in\mathbb{H}_t$ the relaxed strategy can be identified with probability simplex
\begin{align}\label{finite action relaxed strategy}
	\pi^F_t(\cdot|h_t)= \left(\pi^F_t(a|h_t)\right)_{a\in\mathbb{A}^F} \in\mathcal{P}(\mathbb{A}^F)=\left\{u=(u_1,\dotso,u_{\ell})\in[0,1]^{\ell}:\ \sum_{i=1}^{\ell} u_i=1\right\}.
\end{align}
Denote by $\mathcal{A}^{F,r}$ and $\mathcal{A}^F$ the spaces of relaxed and pure strategy space, respectively, with the finite admissible set $\mathbb{A}^{F}$. For $\bm{\pi}^{F1},\bm{\pi}^{F2}\in\mathcal{A}^{F,r}$, define 
\begin{align}\label{distance of strategy}
	d_{\mathcal{A}^{F,r}}(\bm{\pi}^{F1},\bm{\pi}^{F2}) := \sum_{t=0}^T\frac{1}{2^t}\sup_{a\in\mathbb{A}^F,h_{t}\in\mathbb{H}_t}\left|\pi^{F1}_t(a|h_t)-\pi^{F2}_t(a|h_t)\right|. 
\end{align}
The space $\mathcal{A}^{F,r}$ is endowed with the topolgy generated by $d_{\mathcal{A}^{F,r}}$.

For $(s,\bm{\pi}^F,q)\in\mathbb{S}\times\mathcal{A}^{F,r}\times\mathcal{P}(\Theta)$, define
\begin{align}
	V_F(s,\bm{\pi}^F,q) = \displaystyle \int_\Theta\mathbb{E}^{\theta,\bm{\pi}^F}_s\left[\sum_{t=0}^T\gamma^tr(S_t,A_t)\right]q(d\theta).
\end{align}
Let
$$\cH(u)=-\sum_{i=1}^\ell u_i\ln u_i,\quad u=(u_1,\dotso,u_\ell)\in\cP(\cA^F).$$
For $t\in\mathbb{N}$ and $h_t\in\mathbb{H}_t$, with a slight abuse of notation, denote the Shannon's entropy of $\pi_t^F(\cdot|h_t)$ by
\begin{align}
	\mathcal{H}(\pi^F_t) = -\sum_{a\in\mathbb{A}^F} \pi^F_t(a|h_t)\ln(\pi^F_t(a|h_t)).
\end{align}

Let $\psi:\mathcal{P}(\Theta)\mapsto[0,\infty)$ be a bounded, continuous and strictly convex function (see \cite[Proposition 2.1]{zhou2025regret} for such functions). For any $\lambda,\eta\in [0,+\infty)$ and $(s,\bm{\pi},q)\in\mathbb{S}\times\mathcal{A}^{r}\times\mathcal{P}(\Theta)$, define the regularized objective function
\begin{align}\label{V lambda under finite A}
    V_F^{\lambda,\eta}(s,\bm{\pi},q) &= V_F(s,\bm{\pi}^F,q)+\lambda\int_{\Theta}\mathbb{E}_s^{\theta,\bm{\pi}^F}\left[\sum_{t=0}^T\gamma^t\mathcal{H}(\pi^F_t)\right]q(d\theta)+\eta\psi(q).
\end{align}
Denote $\mathcal{S}:=supp(P^*)$ the support of $P^*(\cdot)$. 

\begin{assumption}\label{assumption 2.2}
    \leavevmode
\begin{itemize}
    \item[i)] $\mathcal{S}=supp(P^*)$ is compact.
    \item[ii)] There exists a constant $\bar{M}>0$ such that
    $$f(s'|s,a,\theta)\geq \bar{M},\quad\forall\,(s',s,a,\theta)\in \mathcal{S}^2\times\mathbb{A}\times\Theta.$$
    \item[iii)] There exists a modulus of continuity function $\rho_1(\cdot)$ independent of $\theta\in\Theta$ and $a\in\mathbb{A}$ such that 
    \begin{align}\label{inequ in assump 2.2}
        \left| f(s'|s,a,\theta)-f(\hat{s}'|\hat{s},a,\theta)\right|\leq \rho_1(\left|s-\hat{s}\right|+\left|s'-\hat{s}'\right|),\ \forall (s,s'),(\hat{s},\hat{s}')\in \mathcal{S}^2.
    \end{align}
    \item[iv)] There exists a modulus of continuity function $\rho_2(\cdot)$ independent of $a\in\A$ such that
    \begin{align}\label{rho r s}
    	\left|r(s,a)-r(s',a)\right| \leq \rho_2(\left|s-s'\right|),\quad \forall\,s,s'\in\mathbb{S}.
    \end{align}
\end{itemize}
\end{assumption}

We have the following result.
\begin{proposition}\label{proposition 2.1}
    Suppose Assumption \ref{assumption 2.1} and \ref{assumption 2.2} hold. Let $\lambda>0$ and $\eta\geq 0$. Then for each fixed $s\in\mathbb{S}$, there exists a saddle point $(\bm{\pi}^*,q^*)\in\mathcal{A}^{F,r}\times\mathcal{P}(\Theta)$ for $V_F^{\lambda,\eta}$, that is,
    \begin{align}\label{prop 2.1 inequ}
        V_F^{\lambda,\eta}(s,\bm{\pi}^F,q^*)\leq V_F^{\lambda,\eta}(s,\bm{\pi}^*,q^*)\leq V_F^{\lambda,\eta}(s,\bm{\pi}^*,q),\quad \forall (\bm{\pi}^F,q)\in\mathcal{A}^{F,r}\times\mathcal{P}(\Theta).
    \end{align}
    Furthermore, $\bm{\pi}^*$ is the unique optimizer of $\displaystyle\sup_{\bm{\pi}^F\in\mathcal{A}^{F,r}}V_{F}^{\lambda,\eta}(s,\bm{\pi}^F,q^*)$. In addition, the saddle point is unique if $\eta>0$.
\end{proposition}

Denote
\begin{align}\notag
    C_1 = C_1(\ell)= \frac{\sup_{u\in\mathcal{P}(\mathbb{A}^F)}\mathcal{H}(u)}{1-\gamma}=\frac{\ln \ell}{1-\gamma}\quad\text{and}\quad C_2 = \sup_{q\in\mathcal{P}(\Theta)}\psi(q)\in(0,\infty).
\end{align}
The following result indicates that the saddle point for $V_F^{\lambda,\eta}$ from Proposition \ref{proposition 2.1} is a $(\lambda C_1+\eta C_2)$-saddle point for $V_F$.
\begin{corollary}\label{corollary 2.1}
    Let $\lambda>0$ and $\eta\geq0$. Fix $s\in\mathbb{S}$ and let $(\bm{\pi}^*,q^*)$ be the saddle point in Proposition \ref{proposition 2.1}. Then, for every $(\bm{\pi}^F,q)\in\mathcal{A}^{F,r}\times\mathcal{P}(\Theta)$, 
    \begin{align*}
        V_{F}(s,\bm{\pi}^F,q^*)-(\lambda C_1+\eta C_2)\leq V_{F}(s,\bm{\pi}^*,q^*)\leq V_{F}(s,\bm{\pi}^*,q)+(\lambda C_1+\eta C_2).
    \end{align*}
\end{corollary}

\begin{remark}
For $s\in\mathbb{S}$ and $q\in\mathcal{P}(\Theta)$, define
	\begin{align*}
		\widetilde V_{F}^{\lambda,\eta}(s,q) = \sup_{\bm{\pi}^F\in\mathcal{A}^{F,r}}V_{F}^{\lambda,\eta}(s,\bm{\pi}^F,q).
	\end{align*}
As in Remark \ref{remark 2.5}, $\widetilde V_{F}^{\lambda,\eta}(\cdot)$ can also be solved via a dynamic programming equation. If $\eta>0$, $q\mapsto\widetilde V_{F}^{\lambda,\eta}(s,q)$ is strictly convex. Hence,, its optimizer is unique and coincides with the prior component $q^*$ of saddle point. Once $q^*$ is determined, Proposition \ref{proposition 2.2} implies that the unique optimizer $\pi^*$ of $\widetilde V_{F}^{\lambda,\eta}(s,q^*)$ is also the optimizer of $\displaystyle\sup_{\bm{\pi}^F\in\mathcal{A}^{F,r}}\inf_{q\in\mathcal{P}(\Theta)}V_{F}(s,\bm{\pi}^F,q)$.
	
That is, the saddle point $(\bm{\pi}^*,q^*)$ from Proposition \ref{proposition 2.1} can be obtained by solving $q^*$ for $\inf_q\widetilde V_F^{\lambda,\eta}(s,q)$ and identifying $\bm{\pi}^*$ associated with $q^*$, with the dynamic programming equation serving as a stepping stone. By Corollary \ref{corollary 2.1}, the optimal strategy $\bm{\pi}^*$ is an approximate optimal solution for the problem $V_{F}(s,\bm{\pi}^F,q)$ by choosing sufficiently small $\lambda,\eta>0$.
\end{remark}

\begin{corollary}\label{proposition 2.2}
Fix $s\in\S$. For $\lambda^k>0$ and $\eta^k\geq0$, let $(\bm{\pi}^k,q^k)\in\mathcal{A}^{F,r}\times\mathcal{P}(\Theta)$ be a saddle point for $V^{\lambda^k, \eta^k}_F$. Suppose as $k\to\infty$, $\lambda^k,\eta^k\to 0$ and $(\bm{\pi}^k,q^k)\to(\hat{\bm{\pi}},\hat{q})\in\mathcal{A}^{F,r}\times\mathcal{P}(\Theta)$. Then $(\hat{\bm{\pi}},\hat{q})$ is a saddle point of $V_{F}$.
\end{corollary}
%

Next, we relax the conditions in Assumption \ref{assumption 2.2}(i)(ii), as well as the restriction to a finite action set, and establish our second main result (Theorem \ref{theorem 2.2}).

\ignore{$\mathcal{P}(\mathbb{S})$ (and trivially on $P^*$) is tight since $\mathbb{S}$ is Polish space. Thus,}

To this end, for $\varepsilon\in(0,1)$ we take a compact set $\mathcal{S}_{\varepsilon}\subset\text{supp}(P^*)$ such that $P^*(\mathcal{S}_{\varepsilon})\geq 1-\varepsilon$. Define the actual tail mass $\varepsilon_{s} := P^*(\mathbb{S}\backslash\mathcal{S}_{\varepsilon})$. Pick a point $x_{\varepsilon}\in\mathbb{S}\backslash\mathcal{S}_{\varepsilon}$ and define the relaxed reference measure $P^*_{\varepsilon}\in\mathcal{P}(\mathbb{S})$ by
\begin{align}\label{P* varepsilon}
	P^*_{\varepsilon} = P^*\bm{1}_{\mathcal{S}_{\varepsilon}} +\varepsilon_{s} \delta_{x_{\varepsilon}}.\text{\footnotemark}
	\end{align}
\footnotetext{Here w.l.o.g. we assume $\eps_s>0$. Otherwise, $P_\eps^*=P^*$ and the statement and proof for Theorem \ref{theorem 2.2} can be simplified.}\hspace{-0.15cm}
Then $supp(P^*_{\varepsilon})=\mathcal{S}_{\varepsilon}\cup\{x_{\varepsilon}\}$ and $P^*_{\varepsilon}$ will provide a compactly supported approximation of $P^*$, which we use in the localization argument to remove Assumption \ref{assumption 2.2}(i). Define the approximating transition kernel
\begin{align}
	P_{\varepsilon}(\cdot | s,a,\theta) = P(\cdot| s,a,\theta)\bm{1}_{\mathcal{S}_{\varepsilon}}+(1-P(\mathcal{S}_{\varepsilon}|s,a,\theta))\delta_{x_{\varepsilon}},\quad \forall (s,a,\theta)\in\mathbb{S}\times\mathbb{A}\times\Theta.
\end{align}
Since $P(\cdot|s,a,\theta)\ll P^*(\cdot)$, $P_{\varepsilon}(\cdot|s,a,\theta)\ll P_{\varepsilon}^*(\cdot)$ for any $(s,a,\theta)\in\mathbb{S}\times\mathbb{A}\times\Theta$.

Let $\varepsilon_f\in(0,1)$. For $(s,a,\theta)\in\mathbb{S}\times\mathbb{A}\time\Theta$, define 
\begin{align}\label{P sigma}
	P_{\varepsilon_f}(ds'|s,a,\theta) &= (1-\varepsilon_f )P_{\varepsilon}(ds'|s,a,\theta) +\varepsilon_f P_{\varepsilon}^*(ds') \notag\\
	& = \begin{cases}
		(1-\varepsilon_f)P(ds'|s,a,\theta) + \varepsilon_f P^*(ds') &\quad s'\in\mathcal{S}_{\varepsilon}, \\
		(1-\varepsilon_f)(1-P(\mathcal{S}_{\varepsilon}|s,a,\theta))+\varepsilon_s\varepsilon_f &\quad s'=x_{\varepsilon}.
	\end{cases}
\end{align}
Thereupon, by (\ref{P sigma}), for each $(s,a,\theta)\in\mathcal{S}_{\varepsilon}\times\mathbb{A}\times\Theta$, define density
\begin{align}\label{f sigma}
	f_{\varepsilon_f}(s'|s,a,\theta) := \frac{P_{\varepsilon_f}(ds'|s,a,\theta)}{P_{\varepsilon}^*(ds')}=\begin{cases}
		(1-\varepsilon_f)f(s'|s,a,\theta)+\varepsilon_f &\quad s'\in\mathcal{S}_{\varepsilon}, \\		
		\frac{(1-\varepsilon_f)(1-P(\mathcal{S}_{\varepsilon}|s,a,\theta))+\varepsilon_s\varepsilon_f}{\varepsilon_s} &\quad s'=x_{\varepsilon}.
	\end{cases}
\end{align}
Obviously, $f_{\varepsilon}(s'|s,a,\theta)>\varepsilon_f>0$. For $s'\in\mathcal{S}_{\varepsilon}$, Assumption \ref{assumption 2.1}(i) gives
$$f_{\varepsilon_f}(s'|s,a,\theta)\leq (1-\varepsilon_f)M+\varepsilon_f\leq M.$$
 For $s'=x_{\varepsilon}$, $1-P(\mathcal{S}_{\varepsilon}|s,a,\theta)=\int_{\mathbb{S}\backslash\mathcal{S}_{\varepsilon}}f(s''|s,a,\theta)P^*(ds'')\leq M\varepsilon_s$ and therefore $f_{\varepsilon_f}(s'|s,a,\theta)\leq M$. 

Now we approximate the bounded, possibly uncountable action space $\mathbb{A}\subset\mathbb{R}^d$ by finite subsets. For $n\in\mathbb{R}^+$, choose $\frac{1}{n}-$net $\mathbb{A}^{F} = \{a_1,...a_{N_n}\}\subset \mathbb{A}$ with $N_{n}\in\mathbb{N}^+$ and define a measurable map $G_n: \mathbb{A}\mapsto\mathbb{A}^{F}$ such that
\begin{align}\label{Gn}
	\left|G_n(a)-a\right|<\frac{1}{n},\quad\forall\,a\in\mathbb{A}.
\end{align}
Then, for any relaxed strategy $\bm{\pi}=(\pi_t)_{t\in\mathbb{N}}\in\mathcal{A}^r$, define its discretized version $\bm{\pi}^F = (\pi^F_t)_{t\in\mathbb{N}}$ by taking the push-forward of $\pi_t\in\mathcal{A}^r$ under $G_n$. More precisely, for every $B\in\mathcal{B}(\mathbb{A}^{F})$, set $\pi^F_t(B|h_t):=\pi_t(G_n^{-1}(B)|h_t)$ for any $h_t\in\mathbb{H}_t$ and $t\in\mathbb{N}$. With a slight abuse of notation, for each $\bm{\pi}\in\mathcal{A}^r$, we write $G_n(\bm{\pi})=\bm{\pi}^F\in\mathcal{A}^{F,r}$. 


\begin{assumption}\label{assumption 2.3}
	\leavevmode
	\begin{itemize}
		\item[i)] There exists a modulus of continuity function $\rho_3(\cdot)$ independent of $\theta\in\Theta$ such that
		\begin{align}\label{rho a in assump 2.3}
			\left| f(\tilde{s}|s,a,\theta)-f(\tilde{s}|s,a',\theta)\right|\leq \rho_3(\left|a-a'\right|),\quad \forall a,a'\in\mathbb{A},\ (s,\tilde{s})\in \mathcal{S}^2.
		\end{align}
		\item[ii)] There exists a modulus of continuity function $\rho_4(\cdot)$ such that
		\begin{align}\label{rho r}
			\left|r(s,a)-r(s,a')\right|\leq\rho_4(\left|a-a'\right|),\quad \forall a,a'\in\mathbb{A},\ s\in\mathbb{S}.
		\end{align}
	\end{itemize}
\end{assumption}

Take any $T_0\in\N^+$ with $T_0\leq T$ and let
$$\eps_{T_0}:=M\sum_{t=T_0+1}^T\gamma^t=\frac{M\gamma^{T_0+1}(1-\gamma^{T-T_0})}{1-\gamma}.\text{\footnotemark}$$
\footnotetext{For $x\in(0,1)$ we set $x^\infty:=0$. For $x=1$ and $n\in\N^+$ we set $\frac{1-x^n}{1-x}:=\lim_{y\to 1}\frac{1-y^n}{1-y}=n$.}
Denote
\begin{align*}
&\eps_1=\eps_1(T_0):=2\varepsilon_{T_0} + M\sum_{t=0}^{T_0}\gamma^t\left[\rho_4\left(\frac{1}{n}\right)+t\rho_3\left(\frac{1}{n}\right)\right],\\
&\eps_2:=2\varepsilon_{T_0} +(2M^2\eps_s+2M\eps_f)\sum_{t=0}^{T_0}t\gamma^t,\\
&\eps_3:=\lambda C_1(N_n)+\eta C_2=\frac{\lambda\ln N_n}{1-\gamma}+\eta C_2.
\end{align*}

\begin{theorem}\label{theorem 2.2}
	Suppose that Assumption \ref{assumption 2.1}, \ref{assumption 2.1}(iii)(iv) and \ref{assumption 2.3} hold. For $s\in\mathbb{S}$, let $(\bm{\pi}^*,q^*)\in\tilde{\mathcal{A}}^{F,r}\times\mathcal{P}(\Theta)$ be a saddle point for $V_F^{\lambda,\eta}$ from Proposition \ref{proposition 2.1}. Then $(\bm{\pi}^*,q^*)$ is an $\tilde{\varepsilon}$-saddle point for the problem $V(s,\bm{\pi},q)$, i.e.,
	$$V(s,\bm{\pi},q^*)-\tilde{\varepsilon}\leq V(s,\bm{\pi}^*,q^*)\leq V(s,\bm{\pi}^*,q)+\tilde{\varepsilon},\quad \forall(\bm{\pi},q)\in\mathcal{A}^r\times\mathcal{P}(\Theta),$$
	where $\tilde{\varepsilon}:=\eps_1+2\eps_2+\eps_3$. In particular, $\bm{\pi}^*$ is $2\tilde{\varepsilon}$-optimal for the original problem $\displaystyle\sup_{\bm{\pi}\in\mathcal{A}^r} \inf_{\theta\in\Theta}V(s,\bm{\pi},\theta)$.
\end{theorem}

\begin{remark}
Here, $\eps_1$ is the error arising from the discretisation of the action space $\A$ (Lemma \ref{Lemma 3.8}), which vanishes if $\A$ is finite. The term $2\eps_2$ is the error due to the modification of the transition kernel $P(\cdot|s,a,\theta)$ (Lemma \ref{Lemma 3.9}), while $\eps_3$ is the error introduced by entropy regularization (Corollary \ref{corollary 2.1}).
\end{remark}

\section{Proofs of the Results in Section 2}
\noindent In this section, we present the proofs of results stated in Section 2 for the case $T=\infty$. The case $T<\infty$ follows by similar arguments and thus is omitted.

\subsection{Proof of Theorem \ref{theorem 2.1}}

To prove Theorem \ref{theorem 2.1}, we apply the Minimax Theorem (\cite[Corollary 2]{kallenberg1997foundations}) to build (\ref{theorem 2.1 equ}) and the Kakutani-Fan's fix-point Theorem to establish the existence of a saddle point. Two technical difficulties arise. First, when $\mathbb{A}$ is uncountable, a difficulty is to equip spaces $\mathcal{A}^r$ and $\mathcal{A}$ with suitable topologies under which they are Polish spaces. Second, for fixed $s\in\mathbb{S}$ and $q\in\mathcal{P}(\Theta)$, in applying Minimax Theorem and Kakutani-Fan's Theorem, the map $\bm{\pi}\mapsto V(s,\bm{\pi},q)$ is not concave for $\bm{\pi}\in\mathcal{A}^r$ as illustrated by the following example.


\begin{example}\label{example 3.1}
	Consider the example in Remark \ref{remark 2.2 with example} under $\theta_1\in\Theta$. Let $T=1$ and $\gamma=1$. We retain the transitions in that example but change the rewards that $r(s_c,a)=10$ and all other rewards will be $0$.  Given $\bm{\pi},\bm{\pi}'\in\mathcal{A}^r$ as 
	\begin{align*}
		\pi_0 = (1,0),\ \pi_1=(1,0)\hspace{10pt} and\hspace{10pt} \pi'_0=(0,1),\ \pi'_1= (0,1).
	\end{align*}
	Then, for $\tilde{\bm{\pi}}=\frac{1}{2}(\bm{\pi}+\bm{\pi}')$,
	\begin{align*}
		\tilde{\pi}_0=\tilde{\pi}_1=(\frac{1}{2},\frac{1}{2}).
	\end{align*}
	We can easily find that
	\begin{align*}
		\frac{1}{2}V(s,\bm{\pi},\theta_1)+\frac{1}{2}V(s,\bm{\pi}',\theta_1)=5>2.5=V(s,\tilde{\bm{\pi}},\theta_1)
	\end{align*}
	Thus, the map $\bm{\pi}\mapsto V(s,\bm{\pi},\theta)$ is not concave on $\mathcal{A}^r$.
\end{example}

To address these two difficulties, we introduce randomized strategy through ex ante randomization over pure strategy, obtaining the payoff is linear in the strategy variable. Define the randomized strategy space
\begin{align*}
    \tilde{\mathcal{A}} = \{\mu\in \mathcal{P}(\mathcal{A}): \mu\ \text{is finitely supported on } \mathcal{A}\}.
\end{align*}
Denote $\text{supp}(\mu)$ the support of $\mu$ and let $P_{\bm{\alpha}}\in[0,1]$ be the probability of selecting $\bm{\alpha}\in\mathcal{A}$. Thus, $P_{\bm{\alpha}}>0$ on $\text{supp}(\mu)$ and $P_{\bm{\alpha}}=0$ elsewhere. Each $\mu\in\tilde{\mathcal{A}}$ admits representation
\begin{align}\label{formula of mu}
    \mu = \sum_{\bm{\alpha}\in\text{supp}(\mu)} P_{\bm{\alpha}}\delta_{\bm{\alpha}},\quad \sum_{\bm{\alpha}\in\text{supp}(\mu)}P_{\bm{\alpha}}=1.
\end{align}
We equip $\tilde{\mathcal{A}}$ with metric
\begin{align}\label{distance on randomized}
    d_{\tilde{\mathcal{A}}}(\mu,\mu') = \sup_{\bm{\alpha}\in\mathcal{A}}\left|P_{\bm{\alpha}}-P'_{\bm{\alpha}}\right|,
\end{align}
and endow it with topology introduced by this metric. Define $P^{\theta,\mu} := \mu\otimes P^{\theta,\bm{\alpha}}$, a probability measure on $\text{supp}(\mu)\times\Omega$.

\begin{lemma}\label{Lemma 3.1}
    For every $\mu\in\tilde{\mathcal{A}}$, there exists a relaxed strategy $\bm{\pi}\in\mathcal{A}^r$, independent of $\theta\in\Theta$, such that for each $t\in\mathbb{N}$ and $B\in\mathcal{B}(\mathbb{A})$, 
    \begin{align}\label{pi_t generated by mu}
        \pi_t(B|h_t) = P^{\theta,\mu}(A_t\in B|H_t = h_t),\quad P^{\theta, \mu}\text{-a.s. } h_t=({\bm{s}_{0:t}},a_0,...,a_{t-1})\in\mathbb{H}_t.
    \end{align}
\end{lemma}

\begin{proof}
    Fix $\mu\in\tilde{\mathcal{A}}$ and $\theta\in\Theta$. At every $t\in \mathbb{N}$, taking $\bm{s}_{0:t}\in\mathbb{S}^{t}$ and any $h_t = (\bm{s}_{0:t}, a_0,...,a_{t-1})\in\mathbb{H}_t$, by (\ref{formula of mu}), we have
    \begin{align}
        P^{\theta,\mu}(A_t\in B|H_t=h_t) 
        &= \frac{\displaystyle\sum_{\bm{\alpha}\in\text{supp}(\mu)}P_{\bm{\alpha}}\bm{1}_{\{\alpha_t(h_t)\in B\}} \prod_{i=0}^{t-1} f(s_{i+1}|s_i,a_i,\theta)\bm{1}_{\{\alpha_i(h_i)=a_i\}} }{\displaystyle\sum_{\bm{\alpha}\in\text{supp}(\mu)} P_{\bm{\alpha}}\prod_{i=0}^{t-1} f(s_{i+1}|s_i,a_i,\theta)\bm{1}_{\{\alpha_i(h_i)=a_i\}}}\notag \\
        & = \frac{\displaystyle\sum_{\bm{\alpha}\in\text{supp}(\mu)}P_{\bm{\alpha}}\bm{1}_{\{\alpha_t(h_t)\in B\}} \prod_{i=0}^{t-1}\bm{1}_{\{\alpha_i(h_i)=a_i\}}}{\displaystyle\sum_{\bm{\alpha}\in\text{supp}(\mu)}P_{\bm{\alpha}} \prod_{i=0}^{t-1}\bm{1}_{\{\alpha_i(h_i)=a_i\}}}\notag \\
        & = \frac{\mu(\{\bm{\alpha}:\alpha_t(h_t)\in B,\alpha_{t-1}(h_{t-1})=a_{t-1},\cdots,\alpha_0(s_0)=a_0\})}{\mu(\{\bm{\alpha}:\alpha_{t-1}(h_{t-1})=a_{t-1},\cdots,\alpha_0(s_0)=a_0\})}.\label{P theta mu}
    \end{align}
    For each  $t\in\mathbb{N}$ define $\pi_t(B|h_t)$ by (\ref{P theta mu}). Then $\bm{\pi}=(\pi_t)_{t\in\mathbb{N}}$ is independent of $\theta$ and satisfies (\ref{pi_t generated by mu}).
\end{proof}

Denote $\mathbb{E}^{\theta,\mu}_s$ the expectation under probability measure $P^{\theta,\mu}$ given by $S_0=s$. Then, define 
\begin{align}
    V(s,\mu,q) = \int_{\Theta}\mathbb{E}^{\theta,\mu}_{s}\left[\sum_{t=0}^T\gamma^tr(S_t,A_t)\right]q(d\theta). \label{V(s,mu,q)}
\end{align}

\begin{lemma}\label{Lemma 3.2}
    Suppose that Assumption \ref{assumption 2.1}(i) holds. Let $\mu\in\tilde{\mathcal{A}}$ and $\bm{\pi}\in\mathcal{A}^r$ be the corresponding relaxed strategy satisfying (\ref{pi_t generated by mu}). Then for any $s\in\S$ and $\theta\in\Theta$,
    \begin{align*}
        \mathbb{E}_s^{\theta,\bm{\pi}}\left[\sum_{t=0}^{T}\gamma^t r(S_t,A_t)\right]=\mathbb{E}_s^{\theta,\mu}\left[\sum_{t=0}^{T}\gamma^t r(S_t,A_t)\right].
    \end{align*}
\end{lemma}
\begin{proof}
%
We have that
	\begin{align*}
		&\mathbb{E}^{\theta,\bm{\pi}}_s\left[\sum_{t=0}^{T}\gamma^t r(s_t,a_t)\right]= \sum_{t=0}^{T} \gamma^t \int_{\mathbb{A}^{t+1}}\int_{\mathbb{S}^t}r(s_t,a_t)\pi_t(da_t|h_t)\prod_{i=0}^{t-1}P(ds_{i+1}|s_i,a_i,\theta)\pi_i(da_i|h_i) \\
		& = \sum_{t=0}^{T} \gamma^t \int_{\mathbb{A}^{t+1}}\int_{\mathbb{S}^t}r(s_t,a_t)P^{\theta,\mu}(da_t|h_t)\prod_{i=0}^{t-1}P(ds_{i+1}|s_i,a_i,\theta)P^{\theta,\mu}(da_i|h_i) = \mathbb{E}^{\theta,\mu}_s\left[\sum_{t=0}^{T}\gamma^t r(S_t,A_t)\right].
	\end{align*}
\end{proof}

\begin{lemma}\label{Lemma 3.3}
    Let Assumption \ref{assumption 2.1} i) hold. The map $\mu\mapsto V(s,\mu,q)$ is continuous on $\tilde{\mathcal{A}}$.
\end{lemma}
\begin{proof}
Let $\mu,\mu^n\in\tilde{\mathcal{A}}$ satisfy $d_{\tilde{\mathcal{A}}}(\mu^n,\mu)\to0$ as $n\to\infty$. 
By (\ref{distance on randomized}), for every $\bm{\alpha}\in\text{supp}(\mu)$, we have $P_{\bm{\alpha}}^n\to P_{\bm{\alpha}}$ as $n\to \infty$. Since $\text{supp}(\mu)$ is finite, 
	\begin{align*}
		\mu^n(\text{supp}(\mu)^c) = 1-\mu^n(\text{supp}(\mu)) \to1-\mu(\text{supp}(\mu)) = 0,
	\end{align*}
As a result,
	\begin{align*}
		& \left|V(s,\mu,\theta)-V(s,\mu^n,\theta)\right| \\
		&= \left|\mathbb{E}^{\theta,\mu}_s\left[\sum_{t=0}^T\gamma^t r(S_t,A_t)\right] - \mathbb{E}^{\theta,\mu^n}_s\left[\sum_{t=0}^T\gamma^t r(S_t,A_t)\right] \right|\\
		& = \left|\sum_{\bm{\alpha}\in\text{supp}(\mu)}\mathbb{E}_s^{\theta,\bm{\alpha}}\left[\sum_{t=0}^T\gamma^t r(S_t,A_t)\right] P_{\bm{\alpha}} - \sum_{\bm{\alpha}\in\text{supp}(\mu^n)}\mathbb{E}_s^{\theta,\bm{\alpha}}\left[\sum_{t=0}^T\gamma^t r(S_t,A_t)\right] P^n_{\bm{\alpha}}\right|\\
		&\leq \sum_{\bm{\alpha}\in\text{supp}(\mu)} \left|\mathbb{E}_s^{\theta,\bm{\alpha}}\left[\sum_{t=0}^T\gamma^t r(S_t,A_t)\right]\right|\left|P_{\bm{\alpha}}-P^n_{\bm{\alpha}}\right| + \sum_{\bm{\alpha}\in\text{supp}(\mu^n)\backslash\text{supp}(\mu)}\left|\mathbb{E}_s^{\theta,\bm{\alpha}}\left[\sum_{t=0}^T\gamma^t r(S_t,A_t)\right]\right|P^n_{\bm{\alpha}}\\
		& \leq M\sum_{t=0}^T\gamma^t \left[ \sup_{\bm{\alpha}\in\mathcal{A}}\left|P_{\bm{\alpha}}-P_{\bm{\alpha}}^n\right| + \sum_{\bm{\alpha}\in\text{supp}(\mu^n)\backslash\text{supp}(\mu)}P^n_{\bm{\alpha}} \right]\\
		& = \frac{M}{1-\gamma}\left[d_{\tilde{\mathcal{A}}}(\mu,\mu^n) +\mu^n(\text{supp}(\mu)^c)\right]\to 0,\quad n\to\infty.
	\end{align*}
This further implies that $\left|V(s,\mu,q)-V(s,\mu^n,q)\right|\to 0$ by the dominated convergence theorem (or noticing that the above bound is independent of $\theta$).
\end{proof}

\begin{lemma}\label{Lemma 3.4}
    Let Assumption \ref{assumption 2.1} hold. For each $s\in\mathbb{S}$ and $\mu\in\tilde{\mathcal{A}}$, the map $\theta \mapsto V(s,\mu,\theta)$ is continuous on $\Theta$ and thus $q \mapsto V(s,\mu,q)$ is continuous on $\cP(\Theta)$.
\end{lemma}
\begin{proof}
	Since
	\begin{align*}
		V(s,\mu,\theta) = \sum_{\bm{\alpha}\in\text{supp}(\mu)} V(s,\bm{\alpha},\theta)P_{\alpha}
	\end{align*}
	and $\text{supp}(\mu)$ is finite, it suffices to prove that $\theta\mapsto V(s,\bm{\alpha},\theta)$ is continuous on each $\bm{\alpha}\in\text{supp}(\mu)$.
	
	Fix such a strategy $\bm{\alpha}$ and let $\theta^n\to\theta$ in $\Theta$. Let $\eps>0$. By Assumption \ref{assumption 2.1}(i) we choose $T_0\in\mathbb{N}$ such that
	\begin{align}\label{sum gamma T to infty}
		\left|\mathbb{E}^{\theta,\bm{\alpha}}_s\left[\sum_{t=T_0+1}^{\infty}\gamma^t r(S_t,A_t)\right]\right| \leq \sum_{t=T_0+1}^{\infty}\gamma^t M <\eps.
	\end{align}
Consequently,
	\begin{align*}
		\left|V(s,\bm{\alpha},\theta^n)-V(s,\bm{\alpha},\theta)\right| &\leq \left|\mathbb{E}^{\theta^n,\bm{\alpha}}_s\left[\sum_{t=0}^{T_0}\gamma^t r(S_t,A_t)\right] - \mathbb{E}^{\theta,\bm{\alpha}}_s\left[\sum_{t=0}^{T_0}\gamma^t r(S_t,A_t)\right]\right| \\ &\quad + \left|\mathbb{E}^{\theta^n,\bm{\alpha}}_s\left[\sum_{t=T_0+1}^{\infty}\gamma^t r(S_t,A_t)\right] - \mathbb{E}^{\theta,\bm{\alpha}}_s\left[\sum_{t=T_0+1}^{\infty}\gamma^t r(S_t,A_t)\right]\right|\\
		&\leq \left|\mathbb{E}^{\theta^n,\bm{\alpha}}_s\left[\sum_{t=0}^{T_0}\gamma^t r(S_t,A_t)\right] - \mathbb{E}^{\theta,\bm{\alpha}}_s\left[\sum_{t=0}^{T_0}\gamma^t r(S_t,A_t)\right]\right| + 2\eps.
			\end{align*}

	For  each $t\leq T_0$, $a_t=\alpha_t(h_t)$ where $h_t$ is determined recursively along each state path. By Assumption \ref{assumption 2.1} and the dominated convergence theorem,
	\begin{align*}
		&\left|\mathbb{E}^{\theta^n,\bm{\alpha}}_s\left[\sum_{t=0}^{T_0}\gamma^t r(S_t,A_t)\right] - \mathbb{E}^{\theta,\bm{\alpha}}_s\left[\sum_{t=0}^{T_0}\gamma^t r(S_t,A_t)\right]\right|  \\
		&\leq \sum_{t=0}^{T_0}\gamma^t\int_{\mathbb{S}^t}\left|r(s_t,a_t)\prod_{i=0}^{t-1}f(s_{i+1}|s_i,\alpha_i(h_i),\theta^n)
		 - r(s_t,a_t)\prod_{i=0}^{t-1}f(s_{i+1}|s_i,\alpha_i(h_i),\theta)\right|\prod_{j=1}^t P^*(ds_j)\to 0.
	\end{align*}
Hence,
	\begin{align*}
		\limsup_{n\to\infty} \left|V(s,\bm{\alpha},\theta^n)-V(s,\bm{\alpha},\theta)\right|\leq 2\varepsilon.
	\end{align*}
By the arbitrariness of $\eps>0$, the result follows.
%
\end{proof}

Now, we are ready to prove the Theorem \ref{theorem 2.1}.
\begin{proof}[\rm{\textbf{Proof of Theorem \ref{theorem 2.1}}}]
	\phantomsection
	\label{prf of The 2.1}
The first equality in (\ref{theorem 2.1 equ}) follows directly from the definition of $V(s,\bm{\pi},q)$, and the third equality in (\ref{theorem 2.1 equ}) follows from dynamic programming equation (\ref{Bellman optimal equ}). 

Assume $\Theta$ is compact and thus $\mathcal{P}(\Theta)$ is compact. By Lemma \ref{Lemma 3.3}, the map $\mu\mapsto V(s,\mu,q)$ is linear and continuous on $\tilde{\mathcal{A}}$. By Lemma \ref{Lemma 3.4}, the map $q\mapsto V(s,\mu,q)$ is also linear and continuous for each $\mu\in\tilde{\mathcal{A}}$. Therefore, the minimax theorem (\cite[Corollary 2]{kallenberg1997foundations}) together with Lemma \ref{Lemma 3.2} yields
\begin{align}\label{change order}
    \sup_{\bm{\pi}\in\mathcal{A}^{r}}\inf_{q\in\mathcal{P}(\Theta)}V(s,\bm{\pi},q) \geq\sup_{\mu\in\tilde{\mathcal{A}}}\inf_{q\in\mathcal{P}(\Theta)} V(s,\mu,q) = \inf_{q\in\mathcal{P}(\Theta)}\sup_{\mu\in\tilde{\mathcal{A}}} V(s,\mu,q).
\end{align}
Furthermore, for each $q\in\cP(\Theta)$,
\begin{align}\label{mu hat(alpha) change order}
    \inf_{q\in\mathcal{P}(\Theta)}\sup_{\mu\in\tilde{\mathcal{A}}} V(s,\mu,q)= \inf_{q\in\mathcal{P}(\Theta)}\sup_{\bm{\alpha}\in\mathcal{A}} V(s,\bm{\alpha},q) = 
    \inf_{q\in\mathcal{P}(\Theta)}\sup_{\bm{\pi}\in\mathcal{A}^{r}}V(s,\bm{\pi},q).
\end{align}
This together with \eqref{change order} implies that
\begin{equation}\label{eq03}
\sup_{\bm{\pi}\in\mathcal{A}^{r}}\inf_{q\in\mathcal{P}(\Theta)}V(s,\bm{\pi},q) \geq \inf_{q\in\mathcal{P}(\Theta)}\sup_{\mu\in\tilde{\mathcal{A}}} V(s,\mu,q)=\inf_{q\in\mathcal{P}(\Theta)}\sup_{\bm{\pi}\in\mathcal{A}^{r}}V(s,\bm{\pi},q)\geq \sup_{\bm{\pi}\in\mathcal{A}^{r}}\inf_{q\in\mathcal{P}(\Theta)}V(s,\bm{\pi},q),
\end{equation}
%
which establishes the second equality in (\ref{theorem 2.1 equ}).

Suppose now that both $\mathbb{S}$ and $\mathbb{A}$ are finite. Equip $\mathcal{A}$ with the metric
\begin{align}\label{distance on pure}
	d_{\mathcal{A}}(\bm{\alpha},\bm{\alpha}') = \sum_{t=0}^{\infty} \frac{1}{2^t} \sup_{h_t\in\mathbb{H}_t} \left|\alpha_t(h_t)-\alpha'_t(h_t)\right|.
\end{align}
For each $t\in\mathbb{N}$, the history space $\mathbb{H}_t$ is finite. Consequently,
$\mathcal{A}$ is compact under $d_{\mathcal{A}}$ and $\mathcal{P}(\mathcal{A})$ is also compact under weak topology. We therefore remove the finite-support restriction in $\tilde{\mathcal{A}}$ and consider the randomized strategy space $\tilde{\mathcal{A}}':=\mathcal{P}(\mathcal{A})$. 

The construction in Lemmas \ref{Lemma 3.1} and \ref{Lemma 3.2} extend to $\tilde{A}'$ by replacing finite sums over pure strategies with integrals against $\mu$. For each $q\in\mathcal{P}(\Theta)$, the map $\bm{\alpha}\mapsto V(s,\bm{\alpha},q)$ is continuous under $d_{\mathcal{A}}$ defined by (\ref{distance on pure}). Indeed, convergence under $d_{\mathcal{A}}$ implies that the strategies eventually coincide over any fixed finite time horizon, while the discounted tails vanish uniformly. Consequently,
\begin{equation}\label{eq01}
\mu\mapsto V(s,\mu,q)\text{ is continuous on } \tilde{\mathcal{A}}'.
\end{equation}
Moreover, by Lemma \ref{Lemma 3.4}, $\theta\mapsto V(s,\bm{\bm{\alpha}},\theta)$ is continuous. Applying the dominated convergence theorem we can show that $\theta\mapsto V(s,\mu,\theta)$ is continuous for every $\mu\in\tilde{\mathcal{A}}'$. As a result,
\begin{equation}\label{eq02}
q\mapsto V(s,\mu,q)\text{ is continuous on } \cP(\Theta).
\end{equation}
\eqref{eq01} and \eqref{eq02} enable us to apply the minimax theorem and get (\ref{change order}) with $\tilde{\mathcal{A}}$ replaced wih $\tilde{\mathcal{A}}'$.  Then, we may repeat the argument in \eqref{mu hat(alpha) change order} and \eqref{eq03} to establish \eqref{theorem 2.1 equ}.

Now assume $\Theta$ is compact and both $\mathbb{S}$ and $\mathbb{A}$ are finite. We show that the map $(\mu,q)\mapsto V(s,\mu,q)$ is continuous on $\tilde{\mathcal{A}}'\times\cP(\Theta)$. Let $\bm{\alpha}\to\bm{\alpha}^n$ under $d_{\mathcal{A}}(\bm{\alpha},\bm{\alpha}^n)$ in (\ref{distance on pure}). For each fixed $T_0\in\mathbb{N}^+$, since $\mathbb{A}$ and $\mathbb{S}$ are finite, $\alpha^n_t=\alpha_t$ for any $t\leq T_0$ when $n$ is sufficiently large $n$. Using a truncation argument for the time horizon, we can show that
$$\sup_{q\in\cP(\Theta)}\left|V(s,\bm{\alpha}^n,q)-V(s,\bm{\alpha},q)\right| \to 0.$$
This together with the continuity of $q\mapsto V(s,\bm{\alpha},q)$ implies that the map $(\bm{\alpha},q)\mapsto V(s,\bm{\alpha},q)$ is continuous on the compact set $\cA\times\cP(\Theta)$ and thus uniformly continuous. This further implies that map $(\mu,q)\mapsto V(s,\mu,q)$ is continuous.

For fixed $s\in\mathbb{S}$, define the set-valued mapping $\Phi:\tilde{\mathcal{A}}'\times\mathcal{P}(\Theta)\mapsto2^{\tilde{\mathcal{A}}'\times\mathcal{P}(\Theta)}$ by
\begin{align*}
	\Phi(\mu,q)=\left\{(\tilde{\mu},\tilde{q})\in\tilde{\mathcal{A}}'\times\mathcal{P}(\Theta):\tilde{\mu}\in\argmax_{\hat{\mu}\in\tilde{\mathcal{A}}'}V(s,\hat{\mu},q),\ \tilde{q}\in\argmin_{\hat{q}\in\mathcal{P}(\Theta)}V(s,\mu,\hat{q}) \right\}.
\end{align*}
Since $\Theta$ and $\tilde{\mathcal{A}}'$ are compact and convex, $\Phi(\mu,q)$ is nonempty, convex and compact for every $(\mu,q)$. The continuity of $(\mu,q)\mapsto V(s,\mu,q)$ implies $\Phi$ is upper-semicontinuous. By the Kakutani-Fan's fixed-point theorem, there exists $(\mu^*,q^*)\in\Phi(\mu^*,q^*)$ which satisfies
\begin{align*}
	V(s,\mu,q^*)\leq V(s,\mu^*,q^*)\leq V(s,\mu^*,q),\quad \forall (\mu,q)\in\mathcal{P}(\mathcal{A})\times\mathcal{P}(\Theta).
\end{align*}

By the extensions of Lemmas \ref{Lemma 3.1} and \ref{Lemma 3.2}, there exists $\mu^*$-induced $\bm{\pi}^*\in\mathcal{A}^r$ via equation (\ref{P theta mu}) such that $V(s,\bm{\pi}^*,q^*) = V(s,\mu^*,q^*)$. Consequently,
\begin{align*}
	V(s,\bm{\pi}^*,q^*) \leq V(s,\bm{\pi}^*,q),\quad \forall q\in\mathcal{P}(\Theta).
\end{align*}
Moreover, as
\begin{align*}
	V(s,\bm{\pi}^*,q^*) = V(s,\mu^*,q^*)=\sup_{\mu\in\tilde{\mathcal{A}}'}V(s,\mu,q^*)
	=\sup_{\bm{\alpha}\in\mathcal{A}}V(s,\bm{\alpha},q^*)
	=\sup_{\bm{\pi}\in\mathcal{A}^r}V(s,\bm{\pi},q^*).
\end{align*}
it follows that
\begin{align*}
	V(s,\bm{\pi},q^*)\leq V(s,\bm{\pi}^*,q^*)\leq V(s,\bm{\pi}^*,q),\quad \forall(\bm{\pi},q)\in\mathcal{A}^r\times\mathcal{P}(\Theta).
\end{align*}
\end{proof}

\subsection{Proof of Proposition \ref{proposition 2.1} and Corollaries \ref{corollary 2.1}\&\ref{proposition 2.2}}

We first establish Proposition \ref{proposition 2.1} under Assumption \ref{assumption 2.2}, then prove Theorem \ref{theorem 2.2} with the first two conditions of this assumption relaxed. We show Proposition $\ref{proposition 2.1}$ using Kakutani-Fan's fixed-point theorem. The key requirement is a compact, convex domain for the set-valued map. However, the relaxed strategy space is generally not compact. To address this issue, Lemma \ref{Lemma 3.7} provides equicontinuity for the family of optimizers for $\sup_{\bm{\pi}\in\mathcal{A}^{F,r}} V_{F}^{\lambda,\eta}(s,\bm{\pi}^F,q)$. The Arzela-Ascoli theorem allows us to construct a compact strategy space $\bar{\mathcal{A}}^{F,r}\subseteq\mathcal{A}^{F,r}$ for the fixed-point argument. Another essential step is to build the continuity of map $(\bm{\pi}^F,q)\mapsto V_{F}^{\lambda,\eta}(s,\bm{\pi}^F,q)$, where the topology for $\cA^{F,r}$ is specified in \eqref{distance of strategy}

\begin{lemma}\label{Lemma 3.5}
Let Assumptions \ref{assumption 2.1} and \ref{assumption 2.2}(i) hold and $\lambda,\eta\geq0$. The map $(\bm{\pi}^F,q)\mapsto V_F^{\lambda,\eta}(s,\bm{\pi}^F,q)$ is continuous on $\mathcal{A}^{F,r}\times\mathcal{P}(\Theta)$.
\end{lemma}

\begin{proof}
    Fix $s\in\mathbb{S}$. Let $(\bm{\pi}^n,q^n)\to(\bm{\pi},q)$ in $\mathcal{A}^{F,r}\times\mathcal{P}(\Theta)$. We have 
    \begin{align}\label{proof Lemma 3.5 equ1}
        &\left|V_F^{\lambda,\eta}(s,\bm{\pi}^n,q^n)-V_F^{\lambda,\eta}(s,\bm{\pi},q)\right|\notag\\
        &\leq \left|V_F^{\lambda,\eta}(s,\bm{\pi}^n,q^n)-V_F^{\lambda,\eta}(s,\bm{\pi},q^n)\right|  +\left|V_F^{\lambda,\eta}(s,\bm{\pi},q^n)-V_F^{\lambda,\eta}(s,\bm{\pi},q)\right|.
    \end{align}
Consider the first term of (\ref{proof Lemma 3.5 equ1}). Denote $C^* := \max_{\pi\in\mathcal{P}(\mathbb{A}^F)}\mathcal{H}(\pi)=\ln\ell$. Let $\eps>0$. Choose $T_0\in\mathbb{N}^+$ such that 
    \begin{align}\label{L3.5 T infty}
      \sum_{t=T_0+1}^{\infty}\gamma^t(M+\lambda C^*)<\varepsilon.
    \end{align}
There exists $N>0$ such that for all $n>N$,
    \begin{align*}
        &\max_{h_t\in\mathbb{H}_t,a_t\in\cA^F}\left\{\left|\pi_{t}(a_t|h_t)-\pi_{t}^n(a_t|h_t)\right|\right\}+\max_{h_t\in\mathbb{H}_t,a_t\in\cA^F}\left\{\left|\mathcal{H}(\pi_{t}(a_t|h_t))-\mathcal{H}(\pi_{t}^n(a_t|h_t))\right|\right\} \\
        & < \frac{\eps}{\frac{1-(\gamma M)^{T_0+1}}{1-\gamma M}(M+C^*)(T_0+1)\ell+\frac{1}{1-\gamma}\ell} =: \tilde{\varepsilon}.
    \end{align*}
    For convenience, in the following we write $\mathcal{H}(\pi_t)$ and $\mathcal{H}(\pi^n_t)$ as shorthand for $\mathcal{H}(\pi_t(a_t|h_t))$ and $\mathcal{H}(\pi^n_t(a_t|h_t))$.

    For each $\theta\in\Theta$,
    \begin{align*}
        &\left|\mathbb{E}_s^{\theta,\bm{\pi}^n}\left[\sum_{t=0}^{T_0} \gamma^t(r(S_t,A_t)+\lambda\mathcal{H}(\pi_t^n))\right] - \mathbb{E}_s^{\theta,\bm{\pi}}\left[\sum_{t=0}^{T_0} \gamma^t(r(S_t,A_t)+\lambda\mathcal{H}(\pi_t))\right] \right| \\
        &\leq  \left|\mathbb{E}_s^{\theta,\pi^n}\left[ \sum_{t=0}^{T_0} \gamma^tr(S_t,A_t)\right]-\mathbb{E}_s^{\theta,\pi}\left[ \sum_{t=0}^{T_0} \gamma^tr(S_t,A_t)\right]\right|
        +\lambda\left|\mathbb{E}_s^{\theta,\pi^n}\left[\sum_{t=0}^{T_0} \gamma^t\mathcal{H}(\pi_t^n)\right]-\mathbb{E}_s^{\theta,\pi}\left[\sum_{t=0}^{T_0} \gamma^t\mathcal{H}(\pi_t)\right]\right|,
    \end{align*}     
For reward term in the preceding inequality, we have that for $n>N$,
    \begin{align*}
    	&\left|\mathbb{E}_s^{\theta,\pi^n}\left[ \sum_{t=0}^{T_0} \gamma^tr(S_t,A_t)\right]-\mathbb{E}_s^{\theta,\pi}\left[ \sum_{t=0}^{T_0} \gamma^tr(S_t,A_t)\right]\right| \\
    	&\leq \sum_{t=0}^{T_0}\gamma^t\int_{\mathbb{S}^{t}}\sum_{\bm{a}_{0:t}\in(\mathbb{A}^F)^{t+1}}\left|r(s_t,a_t)\prod_{i=0}^t\pi_i(a_i|h_i)-r(s_t,a_t)\prod_{i=0}^t\pi^n_i(a_i|h_i)\right|\,\prod_{i=0}^{t-1}f(s_{i+1}|s_i,a_i,\theta)\,\prod_{i=1}^{t}P^*(ds_{i})\\
    	&\leq \sum_{t=0}^{T_0}\gamma^tM^{t+1}\int_{\mathbb{S}^{t}}\sum_{\bm{a}_{0:t}\in(\mathbb{A}^F)^{t+1}}\sum_{k=0}^t\left(\prod_{i=0}^{k-1}\pi_i(a_i|h_i)\right)\left|\pi_k(a_k|h_i)-\pi^n_k(a_k|h_k)\right|\left(\prod_{i=k+1}^{t}\pi^n_i(a_i|h_i)\right)\prod_{i=1}^{t}P^*(ds_{i})\\
    	&\leq \sum_{t=0}^{T_0}\gamma^tM^{t+1}(t+1)\ell\tilde\eps<\frac{1-(\gamma M)^{T_0+1}}{1-\gamma M}M(T_0+1)\ell\tilde\eps<\eps.
    \end{align*}
For the entropy term,
    \begin{align*}
    	&\left|\mathbb{E}_s^{\theta,\pi^n}\left[\sum_{t=0}^{T_0} \gamma^t\mathcal{H}(\pi_t^n)\right]-\mathbb{E}_s^{\theta,\pi}\left[\sum_{t=0}^{T_0} \gamma^t\mathcal{H}(\pi_t)\right]\right| \\
	&\leq
    	\sum_{t=0}^{T_0}\gamma^t \left(\mathbb{E}^{\theta,\bm{\pi}^n}_s\left[\left|\mathcal{H}(\pi_t^n)-\mathcal{H}(\pi_t)\right|\right]+\left|\mathbb{E}^{\theta,\bm{\pi}^n}_s\left[\mathcal{H}(\pi_t)\right]-\mathbb{E}^{\theta,\bm{\pi}}_s\left[\mathcal{H}(\pi_t)\right]\right|\right)\\
    	&\leq
    	\sum_{t=0}^{T_0}\gamma^t \left(\tilde\eps + \int_{\mathbb{S}^{t}}\sum_{\bm{a}_{0:t}\in(\mathbb{A}^F)^{t+1}}\mathcal{H}(\pi_t)\left|\prod_{i=0}^t \pi_i(a_i|h_i)-\prod_{i=0}^t\pi_i^n(a_i|h_i)\right|\,\prod_{i=0}^{t-1}f(s_{i+1}|s_i,a_i,\theta)\,\prod_{i=1}^{t}P^*(ds_{i})\right) \\
    	&\leq \sum_{i=0}^{T_0}\gamma^t \left(\tilde\eps+ M^tC^*(t+1)\ell\tilde\eps\right)<\tilde\eps\left(\frac{1}{1-\gamma}+\frac{1-(\gamma M)^{T_0+1}}{1-\gamma M} c^*(T_0+1)\ell\right)<\eps.
    \end{align*}
    Combining these estimates, we have that for any $n>N$,
    \begin{align*}
        \left|\mathbb{E}_s^{\theta,\bm{\pi}^n}\left[\sum_{t=0}^{\infty} \gamma^t(r(S_t,A_t)+\lambda\mathcal{H}(\pi_t^n))\right] - \mathbb{E}_s^{\theta,\bm{\pi}}\left[\sum_{t=0}^{\infty} \gamma^t(r(S_t,A_t)+\lambda\mathcal{H}(\pi_t))\right] \right| <(3+\lambda)\varepsilon, 
    \end{align*}
Integrating over $q^n$, we get $\left|V_F^{\lambda,\eta}(s,\bm{\pi}^n,q^n)-V_F^{\lambda,\eta}(s,\bm{\pi},q^n)\right|\to0$.
    
    Next, we consider the second term in (\ref{proof Lemma 3.5 equ1}). Note that
    \begin{align}\label{L3.5 V equs lmabda plus eta}
    	V_F^{\lambda,\eta}(s,\bm{\pi},q) &= \int_{\Theta} V_F^{\lambda,0}(s,\bm{\pi},\theta)q(d\theta) + \eta\psi(q).
    \end{align}
    Let $\theta^n\to\theta$ in $\Theta$. Let $\eps>0$ and choose $T_0\in\N^+$ such that \eqref{L3.5 T infty} holds. Applying the dominated convergence theorem, we get that
    \begin{align*}
    	&\left|\mathbb{E}_s^{\theta^n,\bm{\pi}}\left[\sum_{t=0}^{T_0}\gamma^t r(S_t,A_t)\right] - \mathbb{E}_s^{\theta,\bm{\pi}}\left[\sum_{t=0}^{T_0}\gamma^t r(S_t,A_t)\right]\right| \notag\\
    	&\leq \sum_{t=0}^{T_0}\gamma^t\Bigg|\int_{\mathbb{S}^{t}}\sum_{\bm{a}_{0:t}\in(\mathbb{A}^F)^{t+1}}r(s_t,a_t)\prod_{i=0}^{t-1}f(s_{i+1}|s_i,a_i,\theta^n)P(ds^*_{i+1})\prod_{i=0}^t\pi_t(a_i|h_i)\notag\\
    	&\quad -\int_{\mathbb{S}^{t}}\sum_{\bm{a}_{0:t}\in(\mathbb{A}^F)^{t+1}}r(s_t,a_t)\prod_{i=0}^{t-1}f(s_{i+1}|s_i,a_i,\theta)P(ds^*_{i+1})\prod_{i=0}^t\pi_t(a_i|h_i)\Bigg| \notag\\
	&\to 0.
    \end{align*}
    and
    \begin{align*}
    	&\left|\mathbb{E}^{\theta,\bm{\pi}}_s\left[\sum_{t=0}^{T_0}\gamma^t\mathcal{H}(\pi_t)\right]-\mathbb{E}^{\theta^n,\bm{\pi}}_s\left[\sum_{t=0}^{T_0}\gamma^t\mathcal{H}(\pi_t)\right]\right| \notag\\
    	&= \sum_{t=0}^{T_0}\gamma^t\Bigg|\int_{\mathbb{S}^t}\sum_{\bm{a}_{0:t}\in(\mathbb{A}^F)^{t+1}}\mathcal{H}(\pi_t)\prod_{i=0}^{t-1}f(s_{i+1}|s_i,a_i,\theta)P^*(ds_{i+1})\prod_{i=0}^t\pi_i(a_i|h_i) \notag\\
    	&\quad - \int_{\mathbb{S}^t}\sum_{\bm{a}_{0:t}\in(\mathbb{A}^F)^{t+1}}\mathcal{H}(\pi_t)\prod_{i=0}^{t-1}f(s_{i+1}|s_i,a_i,\theta^n)P^*(ds_{i+1})\prod_{i=0}^t\pi_i(a_i|h_i)\Bigg|\\
	&\to 0.
    \end{align*}
Consequently,
$$\limsup_{n\to\infty}|V_F^{\lambda,0}(s,\bm{\pi},\theta^n)-V_F^{\lambda,0}(s,\bm{\pi},\theta)|\leq 2\eps.$$
By the arbitrariness of $\eps$, we know that the map $\theta\mapsto V_F^{\lambda,0}(s,\bm{\pi},\theta)$ is continuous on $\Theta$, and thus $q\mapsto V_F^{\lambda,0}(s,\bm{\pi},q)$ is continuous on $\cP(\Theta)$.
    By continuity of $\psi(q)$, we conclude that
    \begin{align*}
    	\left|V_F^{\lambda,\eta}(s,\bm{\pi},q^n)-V_F^{\lambda,\eta}(s,\bm{\pi},q)\right|\to 0.
    \end{align*} 
\end{proof}

For $s\in\mathcal{S}$, $q\in\cP(\Theta)$ and $\lambda>0$, consider the Bayesian optimization problem
\begin{align}\label{function F(q)}
    F(s,q) := \sup_{\bm{\pi}^F\in\mathcal{A}^{F,r}}\widetilde V^{\lambda,0}(s,\pi,q)=\sup_{\bm{\pi}^F\in\mathcal{A}^{F,r}}\int_{\Theta}\mathbb{E}_s^{\theta,\bm{\pi}^F}\left[\sum_{t=0}^{\infty}\gamma^t(r(S_t,A_t)+\lambda\mathcal{H}(\pi^F_t))\right]q(d\theta).
\end{align}
Denote $\bar{\mathbb{H}}_t:=\mathcal{S}^{t+1}\times(\mathbb{A}^{F})^t$ the history space restricted on support $\mathcal{S}$, and
\begin{align*}
    q_{|h_t}(d\theta) = \frac{\prod_{i=0}^{t-1}f(s_{i+1}|s_i,a_i,\theta)q(d\theta)}{\int_{\Theta}\prod_{i=0}^{t-1}f(s_{i+1}|s_i,a_i,\tilde{\theta})q(d\tilde{\theta})}
\end{align*}
the posterior based on history $h_t=(s,s_1,...,s_t,a_0,...,a_{t-1})\in\bar{\mathbb{H}}_t$.
The optimal solution $\hat{\bm{\pi}}\in\mathcal{A}^{F,r}$ for (\ref{function F(q)})  is given by
\begin{align}\label{sol of F(q)}
    \hat{\pi}(a|h_{t}) = \frac{\displaystyle\exp\left[\frac{1}{\lambda}\left(r(s_t,a)+\gamma\int_{\Theta}\int_{\mathcal{S}}F(s', q_{|h_t,a,s'})P(ds'|s_t,a,\theta)q_{|h_t}(d\theta)\right)\right]}{\displaystyle\sum_{a'\in\mathbb{A}^F}\exp\left[\frac{1}{\lambda}\left(r(s_t,a')+\gamma\int_{\Theta}\int_{\mathcal{S}}F(s',q_{|h_t,a',s'})P(ds'|s_t,a',\theta)q_{|h_t}(d\theta)\right)\right]}, 
\end{align}
where $q_{|h_t,a,s'}$ is the posterior after taking action $a\in\mathbb{A}^F$ at any $t\in\mathbb{N}$ and observing $S_{t+1}=s'\in\mathcal{S}$.


\begin{lemma}\label{lem01}
Suppose Assumption \ref{assumption 2.2} holds, and let $s\in\mathcal{S}$, $q\in\mathcal{P}(\Theta)$ and $\lambda>0$. Then the strategy $\hat{\bm{\pi}}\in\mathcal{A}^{F,r}$ defined by (\ref{sol of F(q)}) is the unique optimal solution for $F(s,q)$ in \eqref{function F(q)}. That is, if $\tilde{\bm{\pi}}\in\mathcal{A}^{F,r}$ is also optimal for $F(s,q)$, then for every $t\in\mathbb{N}$ and every action path $\bm{a}_{0:t}\in(\mathbb{A}^F)^{t+1}$,
	\begin{align}\label{eq04}
		\hat{\pi}_t(\cdot|\omega_t) = \tilde{\pi}_t(\cdot|\omega_t),\quad (P^*)^t-a.s.
	\end{align}
	where $\omega_t=(s,S_1,\cdots,S_t,\bm{a}_{0:t})$.
\end{lemma} 

\begin{proof}
	For convenience, we write $\mathbb{E}_s^{q,\bm{\pi}^F}[\cdot] = \int_{\Theta}\mathbb{E}_s^{\theta,\bm{\pi}^F}[\cdot]q(d\theta)$. Suppose $\tilde{\bm{\pi}}\in\mathcal{A}^{F,r}$ is another optimal solution distinct from $\hat{\bm{\pi}}$. Let $t^*$ be the first time such that \eqref{eq04} fails. Then, there exists an action path $\bm{a}^*_{0:t^*-1}=(a_0^*,a_1^*,...,a_{t^*-1}^*)\in(\mathbb{A}^{F})^{t^*}$ and measurable set $B\subseteq \mathcal{S}^{t^*}$ such that
		\begin{align}
		\tilde{\pi}_{t^*}(\cdot|\omega_{t^*})\ne\hat{\pi}_{t^*}(\cdot|\omega_{t^*}),\quad \forall \bm{s}_{0:t^*} \in \{s\}\times B
	\end{align}
	along $\bm{a}^*_{0:t^*-1}$, and
	\begin{align*}
		\underbrace{P^* \times\cdots\times P^*}_{t^*}(B)>0.
	\end{align*}
	
By the definition of $t^*$, for any $t<t^*$ and $\bm{a}_{0:t-1}\in\mathbb{A}^{t}$,
	\begin{align*}
		\tilde{\pi}_{t}(a_{t}|S_{0:t},\bm{a}_{0:t-1})=\hat{\pi}_{t}(a_{t}|S_{0:t},\bm{a}_{0:t-1})>0,\quad (P^*)^t\text{-a.s.}.
	\end{align*}
By Assumption \ref{assumption 2.2}(ii),
	\begin{align}\label{unique pi before t*}
		\int_{\Theta}
		\int_{B} \prod_{i=0}^{t^*-1}P(ds_{i+1}|s_i,a_i^*,\theta)\hat{\pi}(a_{i}|\omega_{i})q(d\theta)
		= \int_{\Theta}
		\int_{B}\prod_{i=0}^{t^*-1}P(ds_{i+1}|s_i,a_i^*,\theta)\tilde{\pi}(a_{i}|\omega_{i}) q(d\theta)>0,
	\end{align}
with $s_0=s$. Then on $B$,
	\begin{align*}
		&\mathbb{E}_{s_{t^*}}^{q,\tilde{\bm{\pi}}}\left[\sum_{t=t^*}^{\infty}\gamma^t(r(S_t,A_t)+\lambda\mathcal{H}(\tilde{\pi}_t))\,\Big|\,H_{t^*}=(S_{0:t},\bm{a}_{0:t-1}^*)\right]\\
		&<\mathbb{E}_{s_{t^*}}^{q,\hat{\bm{\pi}}}\left[\sum_{t=t^*}^{\infty}\gamma^t(r(S_t,A_t)+\lambda\mathcal{H}(\hat{\pi}_t))\,\Big|\,H_{t^*}=(S_{0:t},\bm{a}_{0:t-1}^*)\right] =\gamma^{t^*}F\left(S_{t^*},q_{|(S_{0:t},\bm{a}_{0:t-1}^*)}\right). 
			\end{align*}
As a result,
	\begin{align*}
		&\mathbb{E}_s^{q,\tilde{\bm{\pi}}}\left[\sum_{t=0}^{\infty}\gamma^t(r(S_t,A_t)+
		\lambda\mathcal{H}(\tilde{\pi}_t))\right] \\ 
		&= \mathbb{E}_s^{q,\tilde{\bm{\pi}}}\left[\sum_{t=0}^{t^*-1}\gamma^t(r(S_t,A_t)+\lambda\mathcal{H}(\tilde{\pi}_t))+\mathbb{E}_s^{q,\tilde{\bm{\pi}}}\left[\sum_{t=t^*}^{\infty}\gamma^t(r(S_t,A_t)+\lambda\mathcal{H}(\tilde{\pi}_t))\,\Big|\,H_t\right]\right] \\
		& <  \mathbb{E}_s^{q,\tilde{\bm{\pi}}}\left[\sum_{t=0}^{t^*-1}\gamma^t(r(S_t,A_t)+\lambda\mathcal{H}(\hat{\pi}_t))+\gamma^{t^*}F(S_{t^*},q_{|H_{t^*}})\right] \\ 
& =  \mathbb{E}_s^{q,\hat{\bm{\pi}}}\left[\sum_{t=0}^{t^*-1}\gamma^t(r(S_t,A_t)+\lambda\mathcal{H}(\hat{\pi}_t))+\gamma^{t^*}F(S_{t^*},q_{|H_{t^*}})\right]= F(s,q).
	\end{align*}
	This contradicts $\tilde{\bm{\pi}}$ being optimal for $F(s,q)$.	
\end{proof}

\begin{lemma}\label{Lemma 3.7}
    Suppose Assumption \ref{assumption 2.1} and \ref{assumption 2.2} hold. Let $\hat{\bm{\pi}}\in\mathcal{A}^{F,r}$ be the optimal strategy defined by (\ref{sol of F(q)}). For $t\in \mathbb{N}$, there exists a modulus of continuity function $\phi_t(\cdot)$ independent of $q$, such that
    \begin{align}\label{equ in Lemma 3.7}
        \left|\hat{\pi}_t(a|h_{t})-\hat{\pi_t}(a|h'_{t})\right|\leq \phi_t(\left|\bm{s}_{0:t}-\bm{s}'_{0:t}\right|_{\infty}),\quad \forall a\in\mathbb{A}^{F},\ \bm{a}_{0:t-1}\in(\mathbb{A}^F)^{t},\ \bm{s}_{0:t},\bm{s}'_{0:t}\in\mathcal{S}^{t+1} 
    \end{align}
    where $h_{t}=(\bm{s}_{0:t},\bm{a}_{0:t-1})$ and $h'_{t}=(\bm{s}'_{0:t},\bm{a}_{0:t-1})$.
\end{lemma}

\begin{proof}
    For convenience, write $f_{s,a}^{\theta}(s')=f(s'|s,a,\theta)$. Fix two histories $h_{t}=(\bm{s}_{0:t},\bm{a}_{0:t-1})$ and $h'_{t}=(\bm{s}'_{0:t},\bm{a}_{0:t-1})$. 
    We first estimate the difference between their posterior distributions.
    
    By Assumptions \ref{assumption 2.1}(i) and \ref{assumption 2.2}(ii), for $t\geq 1$ there exists a constant $C_t>0$ such that,
    \begin{align*}
        &\bigg|q_{|h_{t}}d(\theta)-q_{|h'_{t}}d(\theta) \bigg| \notag\\
        = &\Bigg| \frac{\prod_{i=0}^{t-1}f^{\theta}_{s_i,a_i}(s_{i+1})q(d\theta)}{\int_{\Theta}\prod_{i=0}^{t-1}f^{\tilde{\theta}}_{s_i,a_i}(s_{i+1})q(d\tilde{\theta})} - \frac{\prod_{i=0}^{t-1}f^{\theta}_{s'_i,a_i}(s'_{i+1})q(d\theta)}{\int_{\Theta}\prod_{i=0}^{t-1}f^{\tilde{\theta}}_{s'_i,a_i}(s'_{i+1})q(d\tilde{\theta})} \Bigg| \notag\\
        \leq & \Bigg|\frac{\prod_{i=0}^{t-1}f^{\theta}_{s_i,a_i}(s_{i+1})q(d\theta)\int_{\Theta}\prod_{i=0}^{t-1}f^{\tilde{\theta}}_{s'_i,a_i}(s'_{i+1})q(d\tilde{\theta})}{\int_{\Theta}\prod_{i=0}^{t-1}f^{\tilde{\theta}}_{s_i,a_i}(s_{i+1})q(d\tilde{\theta})\int_{\Theta}\prod_{i=0}^{t-1}f^{\tilde{\theta}}_{s'_i,a_i}(s'_{i+1})q(d\tilde{\theta})}
         - \frac{\prod_{i=0}^{t-1}f^{\theta}_{s_i,a_i}(s_{i+1})q(d\theta)\int_{\Theta}\prod_{i=0}^{t-1}f^{\tilde{\theta}}_{s_i,a_i}(s_{i+1})q(d\tilde{\theta})}{\int_{\Theta}\prod_{i=0}^{t-1}f^{\tilde{\theta}}_{s_i,a_i}(s_{i+1})q(d\tilde{\theta})\int_{\Theta}\prod_{i=0}^{t-1}f^{\tilde{\theta}}_{s'_i,a_i}(s'_{i+1})q(d\tilde{\theta})} \Bigg| \notag\\
        & + \Bigg| \frac{\prod_{i=0}^{t-1}f^{\theta}_{s_i,a_i}(s_{i+1})q(d\theta)\int_{\Theta}\prod_{i=0}^{t-1}f^{\tilde{\theta}}_{s_i,a_i}(s_{i+1})q(d\tilde{\theta})}{\int_{\Theta}\prod_{i=0}^{t-1}f^{\tilde{\theta}}_{s_i,a_i}(s_{i+1})q(d\tilde{\theta})\int_{\Theta}\prod_{i=0}^{t-1}f^{\tilde{\theta}}_{s'_i,a_i}(s'_{i+1})q(d\tilde{\theta})} 
         - \frac{\prod_{i=0}^{t-1}f^{\theta}_{s'_i,a_i}(s'_{i+1})q(d\theta)\int_{\Theta}\prod_{i=0}^{t-1}f^{\tilde{\theta}}_{s_i,a_i}(s_{i+1})q(d\tilde{\theta})}{\int_{\Theta}\prod_{i=0}^{t-1}f^{\tilde{\theta}}_{s_i,a_i}(s_{i+1})q(d\tilde{\theta})\int_{\Theta}\prod_{i=0}^{t-1}f^{\tilde{\theta}}_{s'_i,a_i}(s'_{i+1})q(d\tilde{\theta})} \Bigg| \\
        \leq & C_t\int_{\Theta} \bigg| \prod_{i=0}^{t-1}f^{\tilde{\theta}}_{s'_i,a_i}(s'_{i+1})-\prod_{i=0}^{t-1}f^{\tilde{\theta}}_{s_i,a_i}(s_{i+1}) \bigg| q(d\theta)
        + C_t\bigg|\prod_{i=0}^{t-1}f^{\theta}_{s_i,a_i}(s_{i+1})-\prod_{i=0}^{t-1}f^{\theta}_{s'_i,a_i}(s'_{i+1}) \bigg|q(d\theta).
    \end{align*}
    Thus, by (\ref{inequ in assump 2.2}), there exist a modulus of continuity function $\tilde{\phi}_t(\cdot)$ independent of $\theta$ such that
    \begin{align}\label{uniform q_{h(t-1)}}
        \left|q_{|h_{t}}(d\theta)-q_{|h'_{t}}(d\theta) \right| \leq \tilde{\phi}_t(\left|\bm{s}_{0:t}-\bm{s}'_{0:t}\right|_{\infty})q(d\theta).
    \end{align}
  For the rest of the proof,  $\tilde{\phi}_t(\cdot)$ represent a modulus of continuity function that may change line by line but is always independent of $q\in\mathcal{P}(\Theta)$.
    
    Let $K=\max\left|F(s,q)\right|$. By (\ref{inequ in assump 2.2}) and (\ref{uniform q_{h(t-1)}}), for $a_t\in\mathbb{A}^F$ and $\theta\in\Theta$, 
    \begin{align*}
        & \bigg| \int_{\mathcal{S}}F(s_{t+1}, q_{|h_{t},a_{t},s_{t+1}}) P(ds_{t+1}|s_{t},a_{t},\theta)- \int_{\mathcal{S}}F(s_{t+1}, q_{|h'_{t},a_{t},s_{t+1}})P(ds_{t+1}|s'_{t},a_{t},\theta)\bigg| \\
        &\leq \bigg| \int_{\mathcal{S}}F(s_{t+1}, q_{|h_{t},a_{t},s_{t+1}}) P(ds_{t+1}|s_{t},a_{t},\theta)- \int_{\mathcal{S}}F(s_{t+1}, q_{|h_{t},a_{t},s_{t+1}})P(ds_{t+1}|s'_{t},a_{t},\theta)\bigg|\\
        &\quad + \bigg| \int_{\mathcal{S}}F(s_{t+1}, q_{|h_{t},a_{t},s_{t+1}}) P(ds_{t+1}|s'_{t},a_{t},\theta)- \int_{\mathcal{S}}F(s_{t+1}, q_{|h'_{t},a_{t},s_{t+1}})P(ds_{t+1}|s'_{t},a_{t},\theta)\bigg|\\
        &\leq \int_{\mathcal{S}}\bigg| F(s_{t+1}, q_{|h_{t},a_{t},s_{t+1}})\bigg|\bigg|f(s_{t+1}|s_{t},a_{t},\theta)-f(s_{t+1}|s'_{t},a_{t},\theta)\bigg|P^*(ds_{t+1})\\
        &\quad +\int_{\mathcal{S}}\bigg| \sup_{\bm{\pi}\in\mathcal{A}^r}\int_{\Theta}\mathbb{E}^{\tilde\theta,\bm{\pi}}_{s_{t+1}}\bigg[\sum_{i=0}^{\infty}\gamma^i(r(S_i,A_i)+\lambda\mathcal{H}(\pi_i))\bigg]q_{|h_{t},a_t,s_{t+1}}(d\tilde\theta)\\
        &\quad -\sup_{\bm{\pi}\in\mathcal{A}^r}\int_{\Theta}\mathbb{E}^{\tilde\theta,\bm{\pi}}_{s_{t+1}}\bigg[\sum_{i=0}^{\infty}\gamma^i(r(S_i,A_i)+\lambda\mathcal{H}(\pi_i))\bigg]q_{|h'_{t},a_t,s_{t+1}}(d\tilde\theta)\bigg|P(ds_{t+1}|s'_{t},a_{t},\theta)\\
        &\leq K\int_{\mathcal{S}}\left|f(s_{t+1}|s_{t},a_{t},\theta)-f(s_{t+1}|s'_{t},a_{t},\theta)\right| P^*(ds_{t+1})\\
        &\quad + \int_{\mathcal{S}}\sup_{\bm{\pi}\in\mathcal{A}^r}\int_{\Theta}\left|\mathbb{E}^{\tilde\theta,\bm{\pi}}_{s_{t+1}}\left[\sum_{i=0}^{\infty}\gamma^i(r(S_i,A_i)+\lambda\mathcal{H}(\pi_i))\right]\right|\left|q_{|h_{t},a_t,s_{t+1}}(d\tilde\theta)-q_{|h'_{t},a_t,s_{t+1}}(d\tilde\theta)\right|P(ds_{t+1}|s'_{t},a_{t},\theta)\\
        &\leq K \rho_1(\left|s_{t}-s'_{t}\right|)+K\int_\mathcal{S}\int_{\Theta}\big|q_{|h_{t},a_t,s_{t+1}}(d\tilde\theta)-q_{|h'_{t},a_t,s_{t+1}}(d\tilde\theta)\big|f(s_{t+1}|s_t',a_t,\theta)P^*(d s_{t+1}) \\
                &\leq K \rho_1(\left|s_{t}-s'_{t}\right|)+KM\int_\mathcal{S}\int_{\Theta}\tilde{\phi}_t\left(\left|\bm{s}_{0:t}-\bm{s}'_{0:t}\right|_{\infty}\right)q(d\tilde\theta)P^*(d s_{t+1}) \\
        &\leq \tilde{\phi}_t(\left|\bm{s}_{0:t}-\bm{s}'_{0:t}\right|_{\infty}).
    \end{align*}
    Following the preceding result, we obtain
    \begin{align*}
        &\Bigg| \left(r(s_{t},a_{t})+\gamma\int_{\Theta}\int_{\mathcal{S}}F(s_{t+1}, q_{|h_{t},a_{t},s_{t+1}})P(ds_{t+1}|s_{t},a_{t},\theta)q_{|h_{t},a_t,s_{t+1}}(d\theta)\right) \\
        &\quad - \left(r(s_{t}',a_{t})+\gamma\int_{\Theta}\int_{\mathcal{S}}F(s_{t+1}, q_{|h'_{t},a_{t},s_{t+1}})P(ds_{t+1}|s'_{t},a_{t},\theta)q_{|h'_{t},a_t,s_{t+1}}(d\theta)\right)\Bigg| \\
        &\leq \rho_2(\left|s_t-s'_t\right|)\\
        &\quad + \Bigg| \int_{\Theta}\int_{\mathcal{S}}F(s_{t+1}, q_{|h_{t},a_{t},s_{t+1}})P(ds_{t+1}|s_{t},a_{t},\theta)q_{|h_{t},a_t,s_{t+1}}(d\theta) \\
        &\quad\quad -\int_{\Theta}\int_{\mathcal{S}}F(s_{t+1}, q_{|h'_{t},a_{t},s_{t+1}})P(ds_{t+1}|s'_{t},a_{t},\theta)q_{|h'_{t},a_t,s_{t+1}}(d\theta) \Bigg| \\
        &\leq  \rho_2(\left|s_t-s'_t\right|) \\
        &\quad + \Bigg| \int_{\Theta}\int_{\mathcal{S}}F(s_{t+1}, q_{|h_{t},a_{t},s_{t+1}})P(ds_{t+1}|s_{t},a_{t},\theta)q_{|h_{t},a_t,s_{t+1}}(d\theta) \\
        &\quad\quad - \int_{\Theta}\int_{\mathcal{S}}F(s_{t+1}, q_{|h_{t},a_{t},s_{t+1}})P(ds_{t+1}|s_{t},a_{t},\theta)q_{|h'_{t},a_t,s_{t+1}}(d\theta) \Bigg|\\
        &\quad + \Bigg| \int_{\Theta}\int_{\mathcal{S}}F(s_{t+1}, q_{|h_{t},a_{t},s_{t+1}})P(ds_{t+1}|s_{t},a_{t},\theta)q_{|h'_{t},a_t,s_{t+1}}(d\theta)\\
        &\quad\quad - \int_{\Theta}\int_{\mathcal{S}}F(s_{t+1}, q_{|h'_{t},a_{t},s_{t+1}})P(ds_{t+1}|s'_{t},a_{t},\theta)q_{|h'_{t},a_t,s_{t+1}}(d\theta) \Bigg| \\
        &\leq \rho_2(\left|s_t-s'_t\right|)+K\int_{\Theta}\left|q_{|h_{t},a_t,s_{t+1}}d(\theta)-q_{|h'_{t},a_t,s_{t+1}} (d\theta)\right| + \Bigg| \int_{\Theta}\tilde\phi_t\left(\left|s_{t}-s'_{t}\right|\right) q_{|h'_{t},a_t,s_{t+1}}(d\theta) \Bigg| \\
        &\leq \tilde{\phi}_t\left(\left|\bm{s}_{0:t}-\bm{s}'_{0:t}\right|_{\infty}\right).
    \end{align*}
    
To sum up, the quantities appearing in (\ref{sol of F(q)}) are uniformly continuous in state path, with modulus of continuity independent of $q$. Hence, (\ref{equ in Lemma 3.7}) holds.
\end{proof}

We are ready to prove Proposition \ref{proposition 2.1}.
\begin{proof}[\rm{\textbf{Proof of Proposition \ref{proposition 2.1}}}]
    Fix $s\in\mathbb{S}$, $\lambda>0$ and $\eta\geq0$.  Let $\phi_t$ be the continuous modulus provided by (\ref{equ in Lemma 3.7}) in Lemma \ref{Lemma 3.7}, and define
    \begin{align}
        \tilde{\mathcal{A}}^{F,r} = \{\bm{\pi}^F\in\tilde{\mathcal{A}}^{F,r}: \pi^F_t\ \text{satisfied}\ (\ref{equ in Lemma 3.7}),\ \forall t\in\mathbb{N}\}.
    \end{align}
 Then $\tilde{\mathcal{A}}^{F,r}$ is compact under $d_{\mathcal{A}^{F,r}}$. 
    
    For fixed $s\in\mathcal{S}$, define set-valued mapping $\Phi: \tilde{\mathcal{A}}^{F,r}\times\mathcal{P}(\Theta)\mapsto2^{\tilde{\mathcal{A}}^{F,r}\times\mathcal{P}(\Theta)}$ by
    \begin{align}\label{set-valued map}
        \Phi(\bm{\pi}^F,q) = \left\{(\tilde{\bm{\pi}},\tilde{q})\in\tilde{\mathcal{A}}^{F,r}\times\mathcal{P}(\Theta): 
\tilde{\bm{\pi}}\in\argmax_{\hat{\bm{\pi}}\in\tilde{\mathcal{A}}^{F,r}}V_F^{\lambda,\eta}(s,\hat{\bm{\pi}},q),\ \tilde{q}\in\argmin_{\hat{q}\in\mathcal{P}(\Theta)}V_F^{\lambda,\eta}(s,\bm{\pi}^F,\hat{q})\right\}.
    \end{align}
    By Lemma \ref{Lemma 3.5} and the compactness of $\mathcal{A}^{F,r}$ and $\mathcal{P}(\Theta)$, $\Phi(\cdot)$ is non-empty and compact. For each $q\in\mathcal{P}(\Theta)$, Lemma \ref{lem01} implies $ \argmax_{\bm{\pi}^F\in\tilde{\mathcal{A}}^{F,r}}V_F^{\lambda,\eta}(s,\bm{\pi}^F,q)$ is singleton. For $\bm{\pi}^F\in\tilde{\mathcal{A}}^{F,r}$, $\argmin_{q\in\mathcal{P}(\Theta)}V^{\lambda,\eta}(s,\bm{\pi},q)$ is convex. Consequently, $\Phi$ is convex. Furthermore, the joint continuity established in Lemma \ref{Lemma 3.5} implies that $\Phi(\bm{\pi}^F,q)$ is upper-semicontinuous. By Kakutani-Fan's fixed-point theorem, there exists $(\bm{\pi}^*,q^*)\in\tilde{\mathcal{A}}^{F,r}\times\mathcal{P}(\Theta)$ such that
    \begin{align} \label{saddle point in pf Pro 2.1}
        V_F^{\lambda,\eta}(s,\bm{\pi}^F,q^*)\leq V_F^{\lambda,\eta}(s,\bm{\pi}^*,q^*)\leq V_F^{\lambda,\eta}(s,\bm{\pi}^*,q),\quad \forall (\bm{\pi}^F,q)\in\tilde{\mathcal{A}}^{F,r}\times\mathcal{P}(\Theta).
    \end{align}
    Moreover, $\bm{\pi}^*$ is unique optimizer for $\sup_{\bm{\pi}^F\in\tilde{\mathcal{A}}^{F,r}}V_F^{\lambda,\eta}(s,\bm{\pi}^F,q)$. Finally, if $\eta>0$ then the map $\displaystyle q \mapsto \sup_{\bm{\pi}^F\in\mathcal{A}^{F,r}}V^{\lambda,\eta}(s,\bm{\pi}^F,q)$ is strictly convex, and thus its minimizer $q^*$ is unique. As a result, $(\bm{\pi}^*, q^*)$ is the unique saddle point.   
\end{proof}

\begin{proof}[\rm{\textbf{Proof of Corollary \ref{corollary 2.1}}}]
    By (\ref{saddle point in pf Pro 2.1}), for every $(\bm{\pi}^F,q)\in\mathcal{A}^{F,r}\times\mathcal{P}(\Theta)$, 
    \begin{align}
        & V_F(s,\bm{\pi}^F,q^*)+\lambda\int_{\Theta}\mathbb{E}_{s}^{\theta,\bm{\pi}^F}\left[\sum_{t=0}^T\gamma^t\mathcal{H}(\pi^F_t)\right]q^*(d\theta)+\eta\psi(q^*) \notag \\ 
        &\leq  V_F(s,\bm{\pi}^*,q^*)+\lambda\int_{\Theta}\mathbb{E}_{s}^{\theta,\bm{\pi}^*}\left[\sum_{t=0}^T\gamma^t\mathcal{H}(\pi^F_t)\right]q^*(d\theta)+\eta\psi(q^*) \label{proof coro 2.1 inequ 1} \\
        &\leq V_F(s,\bm{\pi}^*,q)+\lambda\int_{\Theta}\mathbb{E}_{s}^{\theta,\bm{\pi}^*}\left[\sum_{t=0}^T\gamma^t\mathcal{H}(\pi^F_t)\right]q(d\theta)+\eta\psi(q) \label{proof coro 2.1 inequ 2}.
    \end{align}
    By (\ref{proof coro 2.1 inequ 1}),
    \begin{align*}
        V_F(s,\bm{\pi}^F,q^*)-(\lambda C_1+\eta C_2)\leq V_F(s,\bm{\pi}^*,q^*),\quad \forall\bm{\pi}\in\mathcal{A}^r,
    \end{align*}
    and by (\ref{proof coro 2.1 inequ 2}), 
    \begin{align*}
        V_F(s,\bm{\pi}^*,q^*)\leq V_F(s,\bm{\pi}^*,q)+(\lambda C_1+\eta C_2),\quad \forall q\in\mathcal{P}(\Theta).
    \end{align*}
Hence, $(\bm{\pi}^*,q^*)$ is a $(\lambda C_1+\eta C_2)$-saddle point.
\end{proof}

\begin{proof}[\rm{\textbf{Proof of Corollary \ref{proposition 2.2}}}]
 We have that
    \begin{align*}
        & V_F(s,\bm{\pi}^F,q^n)+\lambda^n\int_{\Theta}\mathbb{E}_{s}^{\theta,\bm{\pi}^F}\left[\sum_{t=0}^T\gamma^t\mathcal{H}(\pi^F_t)\right]q^n(d\theta)+\eta^n\psi(q^n) \notag \\
        &\leq  V_F(s,\bm{\pi}^n,q^n)+\lambda^n\int_{\Theta}\mathbb{E}_{s}^{\theta,\bm{\pi}^n}\left[\sum_{t=0}^T\gamma^t\mathcal{H}(\pi^F_t)\right]q^n(d\theta)+\eta^n\psi(q^n) \notag \\
        & \leq V_F(s,\bm{\pi}^n,q)+\lambda^n\int_{\Theta}\mathbb{E}_{s}^{\theta,\bm{\pi}^n}\left[\sum_{t=0}^T\gamma^t\mathcal{H}(\pi^F_t)\right]q(d\theta)+\eta^n\psi(q).
    \end{align*}
 By Lemma \ref{Lemma 3.5},  the map $(\bm{\pi}^F,q)\mapsto V_F(s,\bm{\pi}^F,q)=V_F^{0,0}(s,\bm{\pi}^F,q)$ is continuous. Sending $n\to\infty$ in the above inequalities, we get that
     \begin{align*}
        V_F(s,\bm{\pi},\hat{q})\leq V_F(s,\hat{\bm{\pi}},\hat{q})\leq V_F(s,\hat{\bm{\pi}},q)
    \end{align*}
\end{proof}

\subsection{Proof of Theorem \ref{theorem 2.2}}

For $\theta\in\Theta$ and $\bm{\pi}\in\mathcal{A}^r$, denote $P^{\theta,\bm{\pi}}_{\varepsilon_f}$ the probability measure on $(\Omega,\mathcal{B}(\Omega))$ such that \eqref{eq06} is satisfied and at every $t\in\mathbb{N}$, $S_{t+1}\sim P_{\varepsilon_f}(\cdot|s_t,a_t,\theta)$ conditioned on $(h_t,a_t)\in\mathbb{H}_t\times\mathbb{A}$. For $\bpi\in\cA^r$, denote
\begin{align}\label{V R}
	V_R(s,\bm{\pi},q) := \int_{\Theta} \tilde{\mathbb{E}}^{\theta,\bm{\pi}}_s\left[\sum_{t=0}^T\gamma^tr(S_t,A_t)\right]q(d\theta),
\end{align}
where $\tilde{\mathbb{E}}^{\theta,\bm{\pi}}_s[\cdot]$ is under probability measure $P^{\theta,\bm{\pi}}_{\varepsilon_f}$.

\begin{lemma}\label{Lemma 3.8}
	Suppose Assumptions \ref{assumption 2.1}(i) and \ref{assumption 2.3} hold. Fix $s\in\mathbb{S}$ and let $T_0\in\N^+$. Then
	\begin{align}\label{lemma 3.8 inequ}
		\left|\sup_{\bm{\pi}\in\mathcal{A}^r}V(s,\bm{\pi},q)-\sup_{\bm{\pi}^F\in\mathcal{A}^{F,r}}V(s,\bm{\pi}^F,q)\right| \leq \varepsilon_1,\quad \forall q\in\mathcal{P}(\Theta).
	\end{align}
\end{lemma}
\begin{proof}
As optimization over relaxed and pure strategies are equivalent for fixed prior and $\mathbb{A}^F\subseteq\mathbb{A}$, it suffices to show that
	\begin{align}\label{Lemma 3.8 inequ by alpha}
		\sup_{\bm{\alpha}\in\mathcal{A}}V(s,\bm{\alpha},q)-\sup_{\bm{\alpha}^F\in\mathcal{A}^{F}}V(s,\bm{\alpha}^F,q) \leq \varepsilon_1,\quad \forall q\in\mathcal{P}(\Theta).
	\end{align}
	
	Fix $\bm{\alpha}\in\mathcal{A}$. For each state path $\bm{s}_{0:t}\in\mathbb{S}^{t+1}$, define recursively that $a_0=\alpha_0(s)$ and $a_i=\alpha_i(\bm{s}_{0:i},a_0,\cdots,a_{i-1})$ for $i=1,\cdots,t$. With a slight abuse of notation define $G_n(\bm{\alpha})\in\mathcal{A}^F$ by $G_n(\alpha_t)=G_n(a_t)$. We show that
	$$\left|V(s,\bm{\alpha},\theta)-V(s,G_n(\bm{\alpha}),\theta)\right|\leq \varepsilon_1,\quad\forall\,\theta\in\Theta.$$
	
We have that
	\begin{align*}
		\left|\mathbb{E}^{\theta,\bm{\alpha}}_{s}\left[\sum_{t=T_0+1}^{\infty}\gamma^t r(S_t,A_t)\right]-\mathbb{E}^{\theta,\bm{\alpha}^F}_{s}\left[\sum_{t=T_0+1}^{\infty}\gamma^t r(S_t,A_t)\right]\right|\leq 2\varepsilon_{T_0}.
	\end{align*}
In addition,
	\begin{align*}
		&\left|\mathbb{E}^{\theta,\bm{\alpha}}_{s}\left[\sum_{t=0}^{T_0}\gamma^t r(S_t,A_t)\right]-\mathbb{E}^{\theta,G_n(\bm{\alpha})}_{s}\left[\sum_{t=0}^{T_0}\gamma^t r(S_t,A_t)\right]\right| \\
		&\leq \sum_{t=0}^{T_0}\gamma^t \int_{\mathbb{S}^{t}}\left|r(s_t,a_t)\prod_{i=0}^{t-1}f(s_{i+1}|s_i,a_i,\theta)-r(s_t,G_n(a_t))\prod_{i=0}^{t-1}f(s_{i+1}|s_i,G_n(a_i),\theta)\right|\prod_{i=1}^{t}P^*(ds_i)\\
		&\leq \sum_{t=0}^{T_0}\gamma^t \int_{\mathbb{S}^{t}}\left|r(s_t,a_t)\prod_{i=0}^{t-1}f(s_{i+1}|s_i,a_i,\theta)-r(s_t,a_t)\prod_{i=0}^{t-1}f(s_{i+1}|s_i,G_n(a_i),\theta)\right|\prod_{i=1}^{t}P^*(ds_i)\\
		&\quad +\sum_{t=0}^{T_0}\gamma^t \int_{\mathbb{S}^{t}}\left|r(s_t,a_t)\prod_{i=0}^{t-1}f(s_{i+1}|s_i,G_n(a_i),\theta)-r(s_t,G_n(a_t))\prod_{i=0}^{t-1}f(s_{i+1}|s_i,G_n(a_i),\theta)\right|\prod_{i=1}^{t}P^*(ds_i)\\
		&\leq M\sum_{t=0}^{T_0}\gamma^t \int_{\mathbb{S}^{t}}\left|\prod_{i=0}^{t-1}f(s_{i+1}|s_i,a_i,\theta)-\prod_{i=0}^{t-1}f(s_{i+1}|s_i,G_n(a_i),\theta)\right|\prod_{i=1}^{t}P^*(ds_i)+M\sum_{t=0}^{T_0}\gamma^t\rho_4\left(\frac{1}{n}\right),
	\end{align*}
where $a_i$ is determined recursively from the state history as above. We have that
	\begin{align*}
	&\int_{\mathbb{S}^{t}}\left|\prod_{i=0}^{t-1}f(s_{i+1}|s_i,a_i,\theta)-\prod_{i=0}^{t-1}f(s_{i+1}|s_i,G_n(a_i),\theta)\right|\prod_{i=1}^{t}P^*(ds_i)\\
		&\leq\sum_{k=0}^{t-1}\int_{\mathbb{S}^{t}}\left(\prod_{i=0}^{k-1}f(s_{i+1}|s_i,a_i,\theta)\right)\left|f(s_{k+1}|s_k,a_k,\theta) - f(s_{k+1}|s_k,G_n(a_k),\theta)\right|\\
		&\quad\quad\quad\left(\prod_{i=k+1}^{t-1}f(s_{i+1}|s_i,G_n(a_i),\theta)\right)\prod_{i=1}^{t}P^*(ds_i) \\
		&\leq t\rho_3\left(\frac{1}{n}\right).
	\end{align*}
	It follows that
	\begin{align*}
		\left|\mathbb{E}^{\theta,\bm{\alpha}}_{s}\left[\sum_{t=0}^{T_0}\gamma^t r(S_t,A_t)\right]-\mathbb{E}^{\theta,G_n(\bm{\alpha})}_{s}\left[\sum_{t=0}^{T_0}\gamma^t r(S_t,A_t)\right]\right|&\leq M\sum_{t=0}^{T_0}\gamma^t\left[\rho_4\left(\frac{1}{n}\right)+t\rho_3\left(\frac{1}{n}\right)\right],
	\end{align*}
and thus
	\begin{align}\label{v alpha - v alpahF}
		\left|V(s,\bm{\alpha},\theta)-V(s,G_n(\bm{\alpha}),\theta)\right|\leq 2\varepsilon_{T_0} + M\sum_{t=0}^{T_0}\gamma^t\left[\rho_4\left(\frac{1}{n}\right)+t\rho_3\left(\frac{1}{n}\right)\right]=  \varepsilon_1.
	\end{align}
As the bound in (\ref{v alpha - v alpahF}) is uniform in $\theta$,
	\begin{align*}
		\left|V(s,\bm{\alpha},q)-V(s,G_n(\bm{\alpha}),q)\right|\leq \int_{\Theta}\left|V(s,\bm{\alpha},\theta)-V(s,G_n(\bm{\alpha}),\theta)\right|q(d\theta) \leq \varepsilon_1,
	\end{align*}
	and thus 
	\begin{align}\notag
		V(s,\bm{\alpha},q)\leq V(s,G_n(\bm{\alpha}),q)+\varepsilon_1\leq\sup_{\bm{\alpha}^F\in\mathcal{A}^F}V(s,\bm{\alpha}^F,q)+\varepsilon_1.
	\end{align}
By the arbitrariness of $\bm{\alpha}\in\mathcal{A}$, (\ref{Lemma 3.8 inequ by alpha}) follows.
\end{proof}

\begin{lemma}\label{Lemma 3.9}
	Suppose Assumptions \ref{assumption 2.1}(i) holds. Fix $s\in\mathbb{S}$ and let $T_0\in\mathbb{N}^+$. Then
	\begin{align}\label{lemma 3.9 inequ}
		\left|V(s,\bm{\pi},q)-V_R(s,\bm{\pi},q)\right| \leq \varepsilon_2,\quad \forall (\bm{\pi},q)\in\mathcal{A}^r\times\mathcal{P}(\Theta).
	\end{align}
\end{lemma}
\begin{proof}
%
As
	\begin{align*}
		\left|V(s,\bm{\pi},q)-V_R(s,\bm{\pi},q)\right| \leq \int_{\Theta}\left|V(s,\bm{\pi},\theta)-V_R(s,\bm{\pi},\theta)\right|q(d\theta),
	\end{align*}
it suffices to establish the bound for the integrand that is uniform in $\theta$.

Fix $1\leq t\leq T_0$. For $k=1,\dotso,t+1$, let $P^{k,\bpi}$ be the probability measure (associated with parameter $\theta$) on $(\Omega,\mathcal{B}(\Omega))$ such that \eqref{eq06} is satisfied, and $S_{k}\sim P$  for $t<k$  and  $S_{k}\sim P_{\eps_f}$ for $t\geq k$ conditioned on $(h_{k-1},a_{k-1})$. Denote $\E^{k,\bpi}[\cdot]$ the associated expectation. Fix $k\in\{1,\dotso,t\}$. Let
$$Y_k=Y_k(H_{k}):=\E^{k,\bpi}[r(S_t,A_t)|H_{k}]=\E^{k+1,\bpi}[r(S_t,A_t)|H_{k}].$$
Note that the two laws $P^{k,\bpi}$ and $P^{k+1,\bpi}$ use the same policy and transition kernels after time \(k\), so their conditional expectations in the above indeed admit a common measurable version \(Y_k\), with \(|Y_k|\le M\).
We have that
\begin{align*}
&\left|\E^{k,\bpi}[Y_k|(H_{k-1},A_{k-1})]-\E^{k+1,\pi}[Y_k|(H_{k-1},A_{k-1})]\right|\\
&=\left|\int_{\mathbb{S}} Y_k(H_{k-1},A_{k-1},s_k) P(ds_k|S_{k-1},A_{k-1},\theta)-\int_{\mathbb{S}} Y_k(H_{k-1},A_{k-1},s_k) P_{\eps_f}(ds_k|S_{k-1},A_{k-1},\theta)\right|\\
&\leq\left|\int_{\mathbb{S}} Y_k(H_{k-1},A_{k-1},s_k) P(ds_k|S_{k-1},A_{k-1},\theta)-\int_{\mathbb{S}} Y_k(H_{k-1},A_{k-1},s_k) P_{\eps}(ds_k|S_{k-1},A_{k-1},\theta)\right|+ 2M\eps_f \\
&\leq 2M^2\eps_s+2M\eps_f.
\end{align*}
Hence,
\begin{align*}
&\left|\E^{k,\pi}[r(S_t,A_t)]-\E^{k+1,\pi}[r(S_t,A_t)]\right|\\
&=\left|\E^{k,\pi}\left[\E^{k,\pi}[Y_k|(H_{k-1},A_{k-1})]\right]-\E^{k+1,\pi}\left[\E^{k+1,\pi}[Y_k|(H_{k-1},A_{k-1})]\right]\right|\\
&=\left|\E^{k,\pi}\left[\E^{k,\pi}[Y_k|(H_{k-1},A_{k-1})]\right]-\E^{k,\pi}\left[\E^{k+1,\pi}[Y_k|(H_{k-1},A_{k-1})]\right]\right|\\
&\leq\left|\E^{k,\pi}\left[\left|\E^{k,\pi}[Y_k|(H_{k-1},A_{k-1})]-\E^{k+1,\pi}[Y_k|(H_{k-1},A_{k-1})]\right|\right]\right|\leq 2M^2\eps_s+2M\eps_f,
\end{align*}
where for the second equality we use the fact that $P^{k,\bpi}$ and $P^{k+1,\bpi}$ agree on \((H_{k-1},A_{k-1})\). Then
\begin{align*}
&\left|\mathbb{E}^{\theta,\bm{\pi}}_s\left[r(S_t,A_t)\right]-\tilde{\mathbb{E}}^{\theta,\bm{\pi}}_s\left[r(S_t,A_t)\right]\right|=\left|\mathbb{E}^{t+1,\bm{\pi}}_s\left[r(S_t,A_t)\right]-\mathbb{E}^{1,\bm{\pi}}_s\left[r(S_t,A_t)\right]\right|\\
&\leq\sum_{k=1}^{t} \left|\E^{k,\pi}[r(S_t,A_t)]-\E^{k+1,\pi}[r(S_t,A_t)]\right|\leq t(2M^2\eps_s+2M\eps_f).
\end{align*}
	Combining these estimates, we obtain that
	\begin{align*}
		&\left|V(s,\bm{\pi},\theta)-V_R(s,\bm{\pi},\theta)\right|\leq 2\eps_{T_0}+\left|\mathbb{E}^{\theta,\bm{\pi}}_s\left[\sum_{t=0}^{T_0}\gamma^tr(S_t,A_t)\right]-\tilde{\mathbb{E}}^{\theta,\bm{\pi}}_s\left[\sum_{t=0}^{T_0}\gamma^tr(S_t,A_t)\right]\right| \\
		&\leq2\eps_{T_0}+(2M^2\eps_s+2M\eps_f)\sum_{t=0}^{T_0}t\gamma^t=\eps_2.
	\end{align*}
\end{proof}

\begin{proof}[\rm{\textbf{Proof of Theorem \ref{theorem 2.2}}}]
By Corollary \ref{corollary 2.1}, for any $(\bm{\pi}^F,q)\in\mathcal{A}^{F,r}\times\mathcal{P}(\Theta)$,
	\begin{align*}
		V_R(s,\bm{\pi}^F,q^*)-\eps_3\leq V_R(s,\bm{\pi}^*,q^*)\leq V_R(s,\bm{\pi}^*,q)+\eps_3.
	\end{align*}
Then for any $\bm{\pi}\in\mathcal{A}^{r}$, by Lemma \ref{Lemma 3.8} and Lemma \ref{Lemma 3.9},
	\begin{align}\label{prf The2.2 pi star inequ}
		 V(s,\bm{\pi},q^*)&\leq \sup_{\bar{\bm{\pi}}\in\mathcal{A}^r} V(s,\bar{\bm{\pi}},q^*)\notag\\
		 &\leq \sup_{\bm{\pi}^F\in\mathcal{A}^{F,r}} V(s,\bm{\pi}^F,q^*)+\varepsilon_1 \notag\\
		 &\leq \sup_{\bm{\pi}^F\in\mathcal{A}^{F,r}} V_R(s,\bm{\pi}^F,q^*)+\varepsilon_2+\varepsilon_1 \notag\\
		 &\leq V_R(s,\bm{\pi}^*,q^*)+\eps_3+\varepsilon_2+\varepsilon_1 \notag \\
		 &\leq V(s,\bm{\pi}^*,q^*)+\eps_3+2\varepsilon_2+\varepsilon_1.
	\end{align}
	
On the other hand, Lemma \ref{Lemma 3.9} implies that for any $\bm{\pi}\in\mathcal{A}^{r}$
	\begin{align*}
		\left|\inf_{q\in\mathcal{P}(\Theta)} V(s, \bm{\pi}, q) - \inf_{q\in\mathcal{P}(\Theta)} V_R(s, \bm{\pi}, q)\right| \leq \sup_{q\in\mathcal{P}(\Theta)}\left|V(s, \bm{\pi}, q)-V_R(s, \bm{\pi}, q)\right|\leq \varepsilon_2.
	\end{align*}
Consequently, for every $q\in\mathcal{P}(\Theta)$,
	\begin{align*}
		V(s,\bm{\pi}^*,q) &\geq \inf_{\bar q\in\mathcal{P}(\Theta)} V(s,\bm{\pi}^*,\bar q)\\
		&\geq \inf_{\bar q\in\mathcal{P}(\Theta)} V_R(s,\bm{\pi}^*,\bar q) -\varepsilon_2 \\
		&\geq V_R(s,\bm{\pi}^*,q^*) -\eps_3-\varepsilon_2\\
		&\geq V(s,\bm{\pi}^*,q^*) -\eps_3-2\varepsilon_2.
	\end{align*} 
%
\end{proof}

\bibliographystyle{plain}
\bibliography{ref}

\begin{thebibliography}{10}

\bibitem{bovy2024imprecise}
Eline~M Bovy, Marnix Suilen, Sebastian Junges, and Nils Jansen.
\newblock Imprecise probabilities meet partial observability: Game semantics
  for robust pomdps.
\newblock {\em arXiv preprint arXiv:2405.04941}, 2024.

\bibitem{chen2024accelerated}
Ziyi Chen and Heng Huang.
\newblock Accelerated policy gradient for s-rectangular robust mdps with large
  state spaces.
\newblock Forty-first International Conference on Machine Learning (ICML 2024),
  2024.

\bibitem{gadot2024solving}
Uri Gadot, Esther Derman, Navdeep Kumar, Maxence~Mohamed Elfatihi, Kfir Levy,
  and Shie Mannor.
\newblock Solving non-rectangular reward-robust mdps via frequency
  regularization.
\newblock In {\em Proceedings of the AAAI Conference on Artificial
  Intelligence}, volume~38, pages 21090--21098, 2024.

\bibitem{goyal2023robust}
Vineet Goyal and Julien Grand-Clement.
\newblock Robust markov decision processes: Beyond rectangularity.
\newblock {\em Mathematics of Operations Research}, 48(1):203--226, 2023.

\bibitem{grand2026robust}
Julien Grand-Cl{\'e}ment.
\newblock Robust markov decision processes: An introduction using convex
  optimization and game theory.
\newblock {\em arXiv preprint arXiv:2611.06672}, 2026.

\bibitem{grand2026beyond}
Julien Grand-Cl{\'e}ment, Marek Petrik, and Nicolas Vieille.
\newblock Beyond discounted returns: Robust markov decision processes with
  average and blackwell optimality.
\newblock {\em Operations Research}, 2026.

\bibitem{grand2026dynamic}
Julien Grand-Cl{\'e}ment, Nian Si, and Shengbo Wang.
\newblock Dynamic programming-compatible uncertainty sets in robust markov
  decision processes.
\newblock {\em Mathematics of Operations Research}, 2026.

\bibitem{iyengar2005robust}
Garud~N Iyengar.
\newblock Robust dynamic programming.
\newblock {\em Mathematics of Operations Research}, 30(2):257--280, 2005.

\bibitem{kallenberg1997foundations}
Olav Kallenberg.
\newblock {\em Foundations of modern probability}.
\newblock Springer, 1997.

\bibitem{li2026policy}
Mengmeng Li, Daniel Kuhn, and Tobias Sutter.
\newblock Policy gradient algorithms for robust mdp with nonrectangular
  uncertainty sets.
\newblock {\em SIAM Journal on Optimization}, 36(1):120--151, 2026.

\bibitem{li2025rectangularity}
Yan Li and Alexander Shapiro.
\newblock Rectangularity and duality of distributionally robust markov decision
  processes: Y. li, a. shapiro.
\newblock {\em Mathematical Programming}, pages 1--42, 2025.

\bibitem{mannor2016robust}
Shie Mannor, Ofir Mebel, and Huan Xu.
\newblock Robust mdps with k-rectangular uncertainty.
\newblock {\em Mathematics of Operations Research}, 41(4):1484--1509, 2016.

\bibitem{neufeld2023markov}
Ariel Neufeld, Julian Sester, and Mario {\v{S}}iki{\'c}.
\newblock Markov decision processes under model uncertainty.
\newblock {\em Mathematical Finance}, 33(3):618--665, 2023.

\bibitem{nilim2005robust}
Arnab Nilim and Laurent El~Ghaoui.
\newblock Robust control of markov decision processes with uncertain transition
  matrices.
\newblock {\em Operations Research}, 53(5):780--798, 2005.

\bibitem{nilim2003robustness}
Arnab Nilim and Laurent Ghaoui.
\newblock Robustness in markov decision problems with uncertain transition
  matrices.
\newblock {\em Advances in neural information processing systems}, 16, 2003.

\bibitem{ou2025sequential}
Wenfan Ou and Sheng Bi.
\newblock Sequential decision-making under uncertainty: a robust mdps review.
\newblock {\em Annals of Operations Research}, 353(3):1239--1285, 2025.

\bibitem{puterman2014markov}
Martin~L Puterman.
\newblock {\em Markov decision processes: discrete stochastic dynamic
  programming}.
\newblock John Wiley \& Sons, 2014.

\bibitem{satheesh2026provably}
Anirudh Satheesh, Ziyi Chen, Furong Huang, and Heng Huang.
\newblock Provably efficient algorithms for s-and non-rectangular robust mdps
  with general parameterization.
\newblock {\em arXiv preprint arXiv:2602.11387}, 2026.

\bibitem{suilen2024robust}
Marnix Suilen, Thom Badings, Eline~M Bovy, David Parker, and Nils Jansen.
\newblock Robust markov decision processes: A place where ai and formal methods
  meet.
\newblock In {\em Principles of Verification: Cycling the Probabilistic
  Landscape: Essays Dedicated to Joost-Pieter Katoen on the Occasion of His
  60th Birthday, Part III}, pages 126--154. Springer, 2024.

\bibitem{wang2026non}
Shengbo Wang and Nian Si.
\newblock Non-rectangular average-reward robust mdps: Optimal policies and
  their transient values.
\newblock {\em arXiv preprint arXiv:2603.00945}, 2026.

\bibitem{wiesemann2013robust}
Wolfram Wiesemann, Daniel Kuhn, and Ber{\c{c}} Rustem.
\newblock Robust markov decision processes.
\newblock {\em Mathematics of Operations Research}, 38(1):153--183, 2013.

\bibitem{xu2010distributionally}
Huan Xu and Shie Mannor.
\newblock Distributionally robust markov decision processes.
\newblock {\em Advances in Neural Information Processing Systems}, 23, 2010.

\bibitem{zhou2025regret}
Zhou Zhou.
\newblock Regret bound for multi-armed bandits with discounting: a robust
  stochastic control approach.
\newblock {\em Fundamental Research}, 2025.

\end{thebibliography}

\end{sloppypar}
\end{document}